\documentclass[11pt]{article}
\usepackage[T1]{fontenc}
\usepackage{lmodern,microtype}

\usepackage{amsmath,amssymb,amsthm,mathtools,booktabs,needspace,tikz}
\usetikzlibrary{shapes.geometric}

\usepackage[a4paper,left=24mm,right=24mm,top=22mm,bottom=23mm]{geometry}
\definecolor{linkblue}{RGB}{20,60,108}
\usepackage[colorlinks,allcolors=linkblue,bookmarksnumbered]{hyperref}
\hypersetup{pdftitle={The exact multicolor Tur\'an number for C5 and C3},pdfauthor={Xiaona Fang and Jiabao Yang}}
\newtheorem{theorem}{Theorem}[section]
\newtheorem{conjecture}[theorem]{Conjecture}
\newtheorem{lemma}[theorem]{Lemma}

\DeclareMathOperator{\ex}{ex}
\newtheorem{claim}[theorem]{Claim}
\numberwithin{equation}{section}
\renewcommand{\arraystretch}{1.14}

\newcommand{\fl}[1]{\left\lfloor #1\right\rfloor}

\title{The exact multicolor Tur\'an number for $C_5$ while avoiding $C_3$}
\author{Xiaona Fang\footnote{Email: xiaonafang@smail.nju.edu.cn}, Jiabao Yang\footnote{Email: jbyang1215@nju.edu.cn}\\
\small{School of Mathematics, Nanjing University, Nanjing 210093, P.R. China}}
\date{}
\begin{document}
\maketitle
\vspace{-2em}
\begin{abstract}
The multicolor Tur\'an number $\ex_F(H,n)$ is the maximum number of copies of $F$ with pairwise disjoint edge sets on $n$ vertices whose union contains no copy of $H$ with edges from distinct copies of $F$.
Balogh, Liebenau, Mattos, and Morrison proved that $\ex_{C_5}(C_3,n)\le n^2/25+3n/25+o(n)$ and conjectured that $\ex_{C_5}(C_3,n)$ equals the maximum number of copies of $C_5$ with pairwise disjoint edge sets in a balanced blowup of $C_5$.
In this paper, we determine $\ex_{C_5}(C_3,n)$ exactly for sufficiently large $n$.
\end{abstract}

\section{Introduction}

All graphs in this paper are finite and simple.
For a positive integer $n$, let $[n]=\{1,\ldots,n\}$.
For a graph $G$, its vertex set, edge set, number of vertices, number of edges, and chromatic number are denoted by $V(G)$, $E(G)$, $v(G)$, $e(G)$, and $\chi(G)$, respectively.
We denote by $C_\ell$ the cycle of length $\ell$ and by $K_r$ the complete graph on $r$ vertices.
The classical Tur\'an problem~\cite{Turan} asks for the maximum number of edges in a graph on $n$ vertices containing no copy of a fixed graph $H$.

In this paper, we study a related problem introduced by Imolay, Karl, Nagy, and V\'ali~\cite{IKNV}.
Let $F,H$ be fixed graphs and consider a graph $G$ whose edge set is partitioned into the edge sets of $m\ge0$ copies $F_1,\ldots,F_m$ of $F$, so that
\[
E(G)=\bigcup_{i=1}^{m}E(F_i),\quad F_i\cong F,\quad \text{and} \quad E(F_i)\cap E(F_j)=\varnothing \quad \text{for } i\ne j.
\]
A subgraph $J\subseteq G$ is \emph{multicolored} if $|E(J)\cap E(F_i)|\le1$ for every $1\le i\le m$.
Equivalently, if all edges of $F_i$ receive color $i$, then the edges of $J$ have pairwise distinct colors.
The number $\ex_F(H,n)$ is the largest $m$ for which such a decomposition exists on $n$ vertices with no multicolored copy of $H$.
In particular,
\[
\ex_{C_5}(C_3,n)=\max\left\{m:\begin{array}{l}
v(G)=n,\quad E(G)=\bigsqcup_{i=1}^{m}E(F_i),\quad \text{and} \quad F_i\cong C_5,\\
G\text{ contains no multicolored triangle}
\end{array}\right\},
\]
where $\bigsqcup$ denotes a union of pairwise disjoint sets.
A collection of copies of $F$ with pairwise disjoint edge sets is called an \emph{$F$ packing}, and its size is the number of copies in the collection.
Determining $\ex_F(H,n)$ can be difficult even for small graphs $F$ and $H$.
For example, $\ex_{C_3}(C_3,n)$ is closely related to the $(6,3)$ problem studied by Ruzsa and Szemer\'edi~\cite{RS} in 1978.

A graph homomorphism from $H$ to $F$ is a map from $V(H)$ to $V(F)$ that maps adjacent vertices to adjacent vertices.
For fixed graphs $F,H$, each with at least one edge and no isolated vertices, Imolay, Karl, Nagy, and V\'ali~\cite{IKNV} proved that $\ex_F(H,n)$ has quadratic order if and only if no such homomorphism exists.
In that case, they obtained the lower bound $\ex_F(H,n)\ge n^2/v(F)^2-o(n^2)$.
When $\chi(F)<\chi(H)$, they determined the coefficient of $n^2$ as follows.

\begin{theorem}[Imolay, Karl, Nagy, and V\'ali {\cite{IKNV}}]\label{thm:known}
Let $F,H$ be fixed graphs, each with at least one edge and no isolated vertices.
If $\chi(F)<\chi(H)$, then
\[
\ex_F(H,n)=\frac{\chi(H)-2}{2(\chi(H)-1)e(F)}n^2+o(n^2).
\]
\end{theorem}

Since $\chi(C_5)=\chi(C_3)=3$, Theorem \ref{thm:known} does not determine the quadratic coefficient for this pair.
For the pair $(C_5,C_3)$, the general lower bound is $n^2/25-o(n^2)$.
Imolay, Karl, Nagy, and V\'ali~\cite{IKNV} suggested that this bound gives the correct quadratic coefficient.
Kov\'acs and Nagy~\cite{KN} later confirmed this prediction (see also \cite{LY}).

\begin{theorem}[Kov\'acs and Nagy {\cite{KN}}]
As $n\to\infty$, we have $\ex_{C_5}(C_3,n)=n^2/25+o(n^2)$.
\end{theorem}

Their proof also yields an explicit upper bound.
If $t$ copies of $C_5$ have pairwise disjoint edge sets on $n$ vertices and their union contains no multicolored triangle, the argument of Kov\'acs and Nagy~\cite{KN} yields $50t^2/n\le(2n+15)t$.
This yields $t\le n^2/25+3n/10$ and hence $\ex_{C_5}(C_3,n)\le n^2/25+3n/10$ for every positive integer $n$.

Balogh, Liebenau, Mattos, and Morrison~\cite{BLMM} further improved the linear term.

\begin{theorem}[Balogh, Liebenau, Mattos, and Morrison {\cite{BLMM}}]\label{thm:BLMM-upper}
For every $\delta>0$, there is an integer $n_\delta$ such that $\ex_{C_5}(C_3,n)\le n^2/25+3n/25+\delta n$ for $n\ge n_\delta$.
\end{theorem}

A balanced blowup of $C_5$ is obtained by replacing each vertex of $C_5$ with an independent set and each edge with a complete bipartite graph between the corresponding sets, where the sizes of any two sets differ by at most one.

\begin{conjecture}[Balogh, Liebenau, Mattos, and Morrison {\cite{BLMM}}]\label{conj:BLMM}
The number $\ex_{C_5}(C_3,n)$ equals the maximum size of a $C_5$ packing in a balanced blowup of $C_5$ on $n$ vertices.
\end{conjecture}

For $n=5q+r$, where $q\ge1$ and $0\le r\le4$, this maximum is $q^2$ if $r\in\{0,1,2\}$ and $q(q+1)$ if $r\in\{3,4\}$; for more details see~\cite{BLMM}.

In this paper, we determine $\ex_{C_5}(C_3,n)$ exactly for sufficiently large $n$.
Our result disproves Conjecture \ref{conj:BLMM} in every residue class modulo five.

\begin{theorem}\label{thm:main}
For sufficiently large integers $q$,
\[
\ex_{C_5}(C_3,5q+r)=q^2+
\begin{cases}
\displaystyle\fl{\frac{7q+8-\sqrt{14q-34}}{49}}, & r=0,\\[12pt]
\displaystyle\fl{\frac{15q+13-2\sqrt{10q-14}}{25}}, & r=1,\\[7pt]
q, & r=2,\\[4pt]
\displaystyle\fl{\frac{7q+1}{5}}, & r=3,\\[6pt]
2q, & r=4.
\end{cases}
\]
\end{theorem}

The rest of the paper is organized as follows.
In Section~\ref{sec:lower}, we prove the lower bound in Theorem~\ref{thm:main} by modifying balanced blowups of $C_5$.
The main idea is to pair edges locally to avoid multicolored triangles and then use a proper edge coloring of an auxiliary multigraph to complete the packing.
In Section~\ref{sec:upper}, 
we prove the upper bound of Theorem~\ref{thm:main}. We first use the stability theorem to obtain an approximate description of the extremal structure, and then refine it through parity arguments and local counting to determine the exact extremal number.

\renewcommand{\arraystretch}{1}

\section{The lower bound}\label{sec:lower}
Throughout the rest of the paper let $n=5q+r$, where $0\le r\le 4$.
We consider only $C_5$ packings whose union contains no multicolored triangle.
We refer to the copies of $C_5$ in a packing as its cycles and assign a distinct color to each of them.
We omit the repetition of the initial vertex when listing the vertices of a cycle.
We denote the term added to $q^2$ in the row indexed by $r$ of Theorem~\ref{thm:main} by $y_r$.
All asymptotic estimates refer to $q\to\infty$.
In particular, $y_r=\gamma_r q+O(\sqrt q)$, where $(\gamma_0,\ldots,\gamma_4)=(1/7,3/5,1,7/5,2)$.
%\pagebreak[4]

In each construction we partition the vertices into five classes $A,B,C,D,E$ in this cyclic order.
For distinct classes $X,Y$, let $XY$ denote the set of pairs with one vertex in each class.
We call an edge between consecutive classes an ordinary edge and an edge between distinct nonconsecutive classes a chord.
Our constructions have no edges within classes, and the chords form a matching in $AC\cup BD$.
Consequently, every triangle contains exactly one chord.
The third vertex of a triangle on an $AC$ chord lies in $B$, and that of a triangle on a $BD$ chord lies in $C$.

\subsection{The cases \texorpdfstring{$r=2,4$}{r = 2, 4}}

\noindent\textbf{Proof of the lower bound of Theorem \ref{thm:main} when $r=2,4$}.
In each class we first label $q$ vertices by the elements of $\mathbb Z/q\mathbb Z$, using $a_i,b_i,c_i,d_i,e_i$ for the vertices with index $i$.
All sums of indices in this construction are modulo $q$.
For $r=2$, add $x$ to $C$ and $e^*$ to $E$.
We use the following cycles.
\[
\begin{array}{ll}
 a_i b_j c_i d_j e_{i+j} & (i,j\in\mathbb Z/q\mathbb Z,\ i\ne j),\\
 a_i b_i x d_i e_{2i} & (i\in\mathbb Z/q\mathbb Z),\\
 a_i c_i b_i d_i e^* & (i\in\mathbb Z/q\mathbb Z).
\end{array}
\]
For $r=4$, add $z$ to $B$ and $e'$ to $E$ as well, and include the $q$ cycles $z c_i d_i e' a_i$.

We first verify that the cycles are edge-disjoint.
For each ordered pair $(i,j)$, the first two families together use $a_i b_j$, $d_j e_{i+j}$, and $e_{i+j}a_i$ exactly once, since $i+j$ runs through all residues when either index is fixed and the other varies.
The first family uses $b_jc_i$ and $c_id_j$ only for $i\ne j$.
The third family uses $b_ic_i$ and the two chords $a_ic_i$ and $b_id_i$.
Only the last family for $r=4$ uses $c_id_i$.
At each added vertex the two neighbors in each cycle are distinct, and neither occurs there in another cycle.

Consider a triangle on $a_ic_i$ with third vertex $b_j$.
If $i\ne j$, then $a_ib_j$ and $b_jc_i$ lie in the same cycle of the first family.
If $i=j$, then $a_ic_i$ and $b_ic_i$ lie in the same cycle of the third family.
The same argument works for $b_jd_j$ with third vertex $c_i$.
The two edges through $x$ or $z$ in any remaining triangle lie in the same cycle by construction.
Thus no triangle is multicolored.
The two packings have $q(q-1)+2q=q^2+q$ and $q^2+2q$ cycles, respectively.
$\hfill\qed$

\subsection{Completing a partial packing}\label{sub:complete}

For $r=0,1,3$, we first specify the cycles containing chords, leaving their vertices in $E$ unspecified.
We then join the remaining edges in $AB$, $BC$, and $CD$ into paths $abcd$, where $a\in A$, $b\in B$, $c\in C$, and $d\in D$.
To complete the cycles, we must choose a vertex in $E$ for each such path and for each cycle that still lacks one vertex.
Two choices must be different whenever they would create the same edge to $E$.
We use the following edge coloring result.

\begin{lemma}\label{lem:color}
Let $\varepsilon>0$, let $f(N)=o(N)$, and let $K=N+O(1)$ be an integer.
Let $F$ be a loopless multigraph with vertex partition $A\cup D$, where $|A|=|D|=N$.
Suppose that every vertex has degree $K$ or $K-1$, and each part spans at most $(1/2-\varepsilon)N$ edges.
Suppose also that, with at most one exception in $A\cup D$, each vertex has at least $N-f(N)$ distinct neighbors in the opposite part.
If $N$ is sufficiently large, then $F$ has a proper edge coloring with $K$ colors.
\end{lemma}

\begin{proof}
For $X=A,D$, let $w_X$ count the edges within $X$ and let $z_X$ count the vertices of degree $K-1$ in $X$.
There are $NK-z_X-2w_X$ edges between the parts.
Thus $z_A-z_D=2(w_D-w_A)$.
Join vertices of degree $K-1$ in opposite parts in pairs until one part has no such vertex left.
There are now an even number of vertices of degree $K-1$ in the other part.
Join these vertices in disjoint pairs.
The resulting multigraph is $K$-regular, and each part spans $w=\max\{w_A,w_D\}$ edges.

Pair the $w$ edges within $A$ bijectively with the $w$ edges within $D$.
We extend each pair in turn to a perfect matching using only edges between the parts, and remove this matching.
Suppose that we have removed $i<w$ matchings.
Each vertex has degree $K-i$, and at most $w-i$ of its incident edges lie within its part.
Reserve the endpoints of the next pair.
If the exceptional vertex exists and is still uncovered, at least $K-w$ edges join it to the opposite part.
Before any removal, each vertex in the opposite part had at least $N-f(N)$ distinct neighbors across the partition and degree $K$.
Thus at most $K-(N-f(N))+1=o(N)$ parallel edges could join any one of them to the exceptional vertex.
The two reserved vertices opposite the exceptional vertex cannot account for all $K-w$ edges.
We can therefore cover the exceptional vertex by one further edge.

We have covered $s=2$ or $3$ vertices in each part.
Every remaining vertex has at least $N-f(N)-i-s>(N-s)/2$ distinct available neighbors in the opposite part.
A nonempty subset of size at most $(N-s)/2$ has at least its size in neighbors, and a larger subset has every remaining vertex of the other part as a neighbor.
Hall's theorem~\cite{Hall} now yields a matching covering all remaining vertices.
After the $w$ removals the multigraph is bipartite and $(K-w)$-regular.
By Kőnig's edge coloring theorem~\cite{Konig}, its edges admit a proper coloring with $K-w$ colors.
Use a different new color for each removed matching and discard the added edges.
\end{proof}

Index the vertices of $A$ and $C$ in rows $(a_i,c_i)$, and those of $B$ and $D$ in columns $(b_j,d_j)$.
A row or column may contain just one vertex.
A row or column is full if it contains both vertices.
It is matched if its two vertices form a chord and unmatched otherwise.
The cycle containing $a_ic_i$ is denoted by $P_i$, and the one containing $b_jd_j$ by $S_j$.
We also use $P_i$ and $S_j$ for their colors.
Reflection interchanges $A$ with $D$ and $B$ with $C$, fixes $E$, and transposes the array of cells.

A cell is full if both its row and its column are full.
In cell $(i,j)$, abbreviated to $ij$ when the indices are clear, the three possible edges are
\[
 L_{ij}=a_i b_j,\quad M_{ij}=b_j c_i,\quad \text{and}\quad R_{ij}=c_i d_j.
\]
We use a position only when both endpoints exist.
The following table specifies four choices for $P_i$.
The vertex $e\in E$ in the last row will be chosen later.
The last three columns list the cells of the prescribed edges other than the chord and the edges incident with $E$.
\begin{equation}\label{eq:patterns}
\begin{array}{c@{\qquad}l@{\qquad}ccc}
\toprule
P_i&\text{cycle}&L&M&R\\
\midrule
\mathrm{I}(j,h,k)&a_i b_j a_h b_k c_i&ij,hj,hk&ik&-\\
\mathrm{II}(j,h,k)&a_i b_j c_h b_k c_i&ij&hj,hk,ik&-\\
\mathrm{III}(j,h,k)&a_i b_j c_h d_k c_i&ij&hj&hk,ik\\
\mathrm{IV}(h,k)&a_i e a_h b_k c_i&hk&ik&-\\
\bottomrule
\end{array}
\end{equation}
For $S_j$ use the reflected cycles, interchanging $L$ with $R$ and transposing each cell.
For instance, $S_j=\mathrm{I}(h,k,i)$ means $d_jc_hd_kc_ib_j$.

The purpose of the array is to keep the two ordinary edges of a possible triangle in the same cell.
For example, a triangle on $a_ic_i$ through $b_j$ uses precisely $L_{ij}$ and $M_{ij}$ in addition to its chord.
In addition to the prescribed edges, we specify the ordinary edges outside $E$ that we omit.
All other edges of the three arrays are called free.
We require that no edge is prescribed twice or both prescribed and omitted.
There are two further conditions.
\begin{enumerate}
\item[(i)] In a matched row $i$, if a prescribed cycle other than $P_i$ uses exactly one of $L_{ij},M_{ij}$, then the other edge is omitted or belongs to $P_i$.
In a matched column $j$ the analogous condition holds for $M_{ij},R_{ij}$ and $S_j$.
\item[(ii)] In each column containing $b_j$, the numbers of free $L$ and $M$ edges are equal.
In each row containing $c_i$, the numbers of free $M$ and $R$ edges are equal.
\end{enumerate}

At each $b_j$, pair the free $L$ and $M$ edges in the same cell whenever both are free, and then pair the remaining ones arbitrarily.
Do the same for the free $M$ and $R$ edges at each $c_i$.
Condition (ii) ensures that every free $M$ edge now lies on one path $abcd$.
In a triangle containing $a_ic_i$, the other two edges are $L_{ij}$ and $M_{ij}$ for some $j$.
If both were free, they now belong to the same path.
If either was prescribed, condition (i) ensures that two edges of the triangle have the same color.
The argument for $b_jd_j$ is identical.

For each position still to be filled by a vertex in $E$, join its two neighbors by an edge of a multigraph $F$ on $A\cup D$.
A path $abcd$ contributes $ad$, and a cycle of type $\mathrm{IV}$ contributes an edge within $A$ or within $D$.
A proper edge coloring of $F$ with the vertices of $E$ completes the packing.
Indeed, no edge incident with $E$ can occur twice, and no triangle meets $E$.
Moreover, if all three edges in a full cell $ij$ are free, then $a_id_j\in E(F)$ by our pairing rule.

Here is a convenient way to check (ii) and the degrees in $F$.
On a row or column let $L,M,R$ count the prescribed and omitted edges together in the three respective arrays.
Let $I$ count the incidences of edges within a part of $F$ at the corresponding vertex $a_i$ or $d_j$, with $I=0$ if that vertex is absent.
In a row we record $(M-R,L-I)$, and in a column we record $(M-L,R-I)$.
The required equalities and the degrees are
\begin{equation}\label{eq:balance}
\begin{array}{lll}
\text{row }i & M-R=|B|-|D| & d_F(a_i)=|B|-(L-I),\\
\text{column }j & M-L=|C|-|A| & d_F(d_j)=|C|-(R-I).
\end{array}
\end{equation}
Each formula concerns only vertices that exist.
For example, there are $|B|-M$ free $M$ edges and $|D|-R$ free $R$ edges in row $i$.
Also, each of the $|B|-L$ free $L$ edges at $a_i$ starts exactly one path.

For later counts we list the changes caused by a single $P_i$ in~\eqref{eq:patterns}.
Unlisted changes are zero, and changes on the same row or column are added.
\begin{equation}\label{eq:changes}
\begin{array}{c@{\quad}cc@{\qquad}cc}
\toprule
 &\text{row }i&\text{row }h&\text{column }j&\text{column }k\\
\midrule
\mathrm{I}&(1,1)&(0,2)&(-2,0)&(0,0)\\
\mathrm{II}&(1,1)&(2,0)&(0,0)&(2,0)\\
\mathrm{III}&(-1,1)&(0,0)&(0,0)&(0,2)\\
\mathrm{IV}&(1,-1)&(0,0)&\text{--}&(0,0)\\
\bottomrule
\end{array}
\end{equation}
For instance, in type $\mathrm{IV}$ the edge $a_i a_h$ in $F$ contributes one incidence at each endpoint, and only $a_h$ loses an $L$ edge.
For an $S_j$ interchange rows and columns.
An omitted $M$ edge adds $(1,0)$ to both its row and its column.
An omitted $L$ edge adds $(0,1)$ to its row and $(-1,0)$ to its column, and an omitted $R$ edge interchanges these two contributions.
Finally, if $t$ cycles have type $\mathrm{II}$ in either orientation, and $L_{BC}$ edges of $BC$ are omitted, then the number $p$ of cycles satisfies
\begin{equation}\label{eq:bc}
 p=|B||C|-L_{BC}-2t.
\end{equation}
Indeed, each cycle of type $\mathrm{II}$ uses three $BC$ edges, and every other cycle uses one.

\subsection{The cases \texorpdfstring{$r=0,1$}{r = 0, 1}}

The next lemma determines how many full rows and columns we may leave unmatched.
We will use the same inequalities in the proof of the upper bound.

\begin{lemma}\label{lem:integer}
For $r\in\{0,1\}$ and sufficiently large $q$, the largest integer $y$ for which some nonnegative integers $u,v$ satisfy the corresponding inequalities below is $y_r$.
\begin{equation}\label{eq:integer}
\begin{array}{c@{\qquad}c@{\qquad}c@{\qquad}c}
\toprule
r&h&\text{first inequality}&\text{second inequality}\\
\midrule
0&q-7y&u+v\le 2h&2y\le (u+1)(v+1)+1\\
1&3q-5y&2u+v\le h&2y-q\le (u+1)(v-1)+1\\
\bottomrule
\end{array}
\end{equation}
For $y=y_r$, we have $h=\Theta(\sqrt q)$ and may choose $1\le u\le v$ with equality in the first inequality.
For $r=0$ we may choose $u=v=h$.
\end{lemma}

\begin{proof}
Increasing $v$ until the first inequality is an equality can only increase the product in the second inequality.
If $r=0$, then $(u+1)(v+1)=(h+1)^2-(u-h)^2$, whose maximum is $(h+1)^2$.
If $r=1$, then $v=h-2u$ and
\[
8(u+1)(v-1)=(h+1)^2-\bigl(4(u+1)-(h+1)\bigr)^2.
\]
Thus the product is at most $\lfloor(h+1)^2/8\rfloor$.
For large $h$, choose $u+1$ to be a nearest integer to $(h+1)/4$.
Then $1\le u\le v$, and the subtracted square is at most four.
The product is an integer lying at most $1/2$ below $(h+1)^2/8$, so it equals the indicated floor.

The left sides of the second inequalities are integers.
Substituting the product bounds and then $y=(q-h)/7$ or $y=(3q-h)/5$, respectively, yields
\[
 (7h+8)^2\ge14q-34\quad(r=0)\quad \text{and}\quad 
 (5h+13)^2\ge4(10q-14)\quad(r=1).
\]
Since $h\ge0$, solving these inequalities for $y$ yields exactly the bounds $y\le y_r$.
At $y=y_r$, the value of $h$ is at least the positive root of the corresponding equality and differs from it by less than seven or five, respectively.
Thus $h=\Theta(\sqrt q)$, and the maximizing choices above satisfy both inequalities.
\end{proof}

\noindent\textbf{Proof of the lower bound of Theorem \ref{thm:main} when $r=0,1$}.
In both cases we use $N$ full rows and $N$ full columns, so that $|A|=|D|=N$.
Let $K=|E|$.
The numbers of unmatched full rows and unmatched full columns are $u$ and $v$, respectively.
Each new matched index below denotes a previously unused full row and a previously unused full column, unless only a row is specified.

\medskip
\noindent \textbf{Case 1.} $r=0$.

Let $y=y_0$, $h=q-7y$, and $g=y-h-1$.
By Lemma~\ref{lem:integer} we may choose $u=v=h$, and $2y\le(h+1)^2+1$ implies $2g\le h^2$.
Also $g\to\infty$.
Choose $N=q-1$ and $K=q$.
Add two rows containing only $c_x,c_z$, respectively, and two columns containing only $b_x,b_z$, respectively.
Thus $|B|=|C|=q+1$.
Use $[h]$ to index both the unmatched full rows and the unmatched full columns.

We pair cells whose row and column have no chord.
For each $i\in[h]$ choose a new matched index $f_i$, prescribe $P_{f_i}=\mathrm{I}(x,i,z)$ and its reflection $S_{f_i}=\mathrm{I}(x,i,z)$, and omit $M_{f_if_i}$.
For each ordered pair of cells $(\lambda,\xi)$ and $(\zeta,\eta)$ we will use three new matched indices $\alpha,\beta,\theta$.
When needed, $\beta_{\lambda\xi}$ denotes the index $\beta$ belonging to the pair whose first cell is $(\lambda,\xi)$.
The following table lists the $2h+2$ pairs involving $x$ or $z$ and two indices $\kappa,\kappa'$ used below.
The last two rows of the table range over $i\in[h]$.
\[
\begin{array}{cccc}
\toprule
(\lambda,\xi)&(\zeta,\eta)&\kappa&\kappa'\\
\midrule
(x,x)&(x,z)&\beta_{zz}&\beta_{xx}\\
(z,z)&(z,x)&\beta_{xx}&\beta_{zz}\\
(i,x)&(x,i)&\beta_{zi}&\beta_{zi}\\
(z,i)&(i,z)&f_i&f_i\\
\bottomrule
\end{array}
\]
Choose $2g$ distinct cells of $[h]\times[h]$, arrange them in $g$ ordered pairs, and for each such pair choose $\kappa=\zeta$ and $\kappa'=\xi$.
We refer to these $g$ pairs as interior pairs.

For every pair in either list use the six cycles
\begin{equation}\label{eq:triple}
\begin{array}{lll}
 P_\alpha=\mathrm{I}(\eta,\theta,\beta),&
 P_\beta=\mathrm{II}(\alpha,\lambda,\xi),&
 P_\theta=\mathrm{IV}(\kappa,\eta),\\
 S_\alpha=\mathrm{I}(\lambda,\theta,\beta),&
 S_\beta=\mathrm{II}(\alpha,\eta,\zeta),&
 S_\theta=\mathrm{IV}(\kappa',\lambda).
\end{array}
\end{equation}
Omit the $M$ edges at $\alpha\alpha,\theta\beta,\beta\theta$.
For each interior pair choose four more new matched indices $\pi,\nu,k,w$ and prescribe
\begin{equation}\label{eq:four}
 P_\pi=\mathrm{I}(\xi,\nu,k),\quad
 P_\nu=\mathrm{IV}(\beta,\xi),\quad
 P_k=\mathrm{I}(\pi,w,x),\quad \text{and}\quad 
 P_w=\mathrm{IV}(k,x).
\end{equation}
Use the reflected prescriptions for $S_\pi,S_\nu,S_k,S_w$, replacing $\xi$ by $\zeta$.
Omit the $M$ edges at $\nu k,k\nu,w\pi,\pi w$.
Finally, arrange the $g$ indices $\pi$ in cyclic order.
In each such row omit the two $M$ edges in the columns of its two neighbors.
These columns are distinct for $g\ge3$.
We omit no other edge of the three arrays.

We now verify the construction.
The number of matched indices on each side is
\[
 h+3(2h+2+g)+4g=7y-1=q-1-h=N-h.
\]
In particular, all the required rows and columns exist.
We check disjointness and condition (i) together.
The cells of the $M$ edges in~\eqref{eq:triple} are
\[
\begin{array}{c@{\quad}ccccc}
 P_\alpha,P_\beta,P_\theta&\alpha\beta&\beta\xi&\theta\eta&\lambda\alpha&\lambda\xi\\
 S_\alpha,S_\beta,S_\theta&\beta\alpha&\zeta\beta&\lambda\theta&\alpha\eta&\zeta\eta .
\end{array}
\]
Only the two cells of the chosen pair have neither coordinate matched, and each occurs once.
Among the $M$ edges in the first row of this display, only those at $\alpha\beta,\lambda\alpha$ have matched columns.
The corresponding $R$ edges belong to $S_\beta,S_\alpha$, respectively.
The $L$ edges of $P_\alpha$ outside row $\alpha$ are at $\theta\eta,\theta\beta$.
The first has its $M$ edge in $P_\theta$, and the second has its $M$ edge omitted.
At $\kappa\eta$ the $L$ edge of $P_\theta$ is in an unmatched row for an interior pair.
For a pair in the table, $M_{\kappa\eta}$ belongs to $P_\kappa$.
Indeed $P_{\beta_{\lambda\xi}}$ uses $M_{\beta_{\lambda\xi}\xi}$, and $P_{f_i}$ uses $M_{f_iz}$.
Of the three $L$ edges of $P_{f_i}$, the two outside its own row lie in the unmatched row $i$.
The same checks hold for the $S$ cycles, since $\zeta=\xi$ in the table and $M_{\lambda\kappa'}$ has color $S_{\kappa'}$ there.

The four $P$ cycles in~\eqref{eq:four} use $M$ edges at $\pi k,\nu\xi,kx,wx$.
Only $\pi k$ has a matched column, and $R_{\pi k}$ belongs to $S_k$.
The $L$ edges outside the row of their own chord occur at the following cells.
\[
\begin{array}{c@{\quad}cccccc}
 \text{cell}&\nu\xi&\nu k&\beta\xi&w\pi&wx&kx\\
 \text{color of }M&P_\nu&\text{omitted}&P_\beta&\text{omitted}&P_w&P_k
\end{array}
\]
Reflection completes the check of (i).
These lists also show that no edges coincide.
In particular, the extra $L$ edge in row $\beta$ is in column $\xi$, distinct from $\alpha$, and each choice of a row $\kappa$ in the table occurs only once.
The extra $L$ edges in unmatched rows from~\eqref{eq:triple} lie in distinct interior cells, disjoint from the columns $x,z$ used by the $P_{f_i}$.
The reflected statement holds for $R$.
No prescribed $M$ edge lies at an omitted cell, since the final cyclic omissions use two indices $\pi$ from different pairs.

We next verify~\eqref{eq:balance} using~\eqref{eq:changes}.
The six cycles in~\eqref{eq:triple}, including their omissions, contribute $(2,1)$ to each of their three new rows and columns.
For instance, row $\theta$ receives $(1,-1)$ from $P_\theta$, $(0,2)$ from $P_\alpha$, and $(1,0)$ from the omission at $\theta\beta$.
Outside these indices the changes at row $\lambda$ and column $\eta$ cancel, leaving $(2,0)$ at row $\zeta$ and column $\xi$.
For an interior pair the four extra cycles and their reflections cancel these last two contributions.
Their new rows and columns receive $(2,1)$ each, except that those indexed by $\pi$ receive $(0,1)$ before the cyclic omissions.
Those omissions add $(2,0)$ to each of them.

The two cycles at $f_i$ and the omission there contribute $(2,1)$ to row and column $f_i$, $(0,2)$ to row and column $i$, and $(-2,0)$ to row and column $x$.
In the table each of $\zeta,\xi$ equals $x$ exactly $h+1$ times and equals $z$ and each $i\in[h]$ once.
Thus the final pairs on both sides are $(2,1)$ at matched indices, $(2,2)$ at unmatched full indices, and $(2,0)$ at $x,z$.
By~\eqref{eq:balance}, condition (ii) holds, and the degrees in $F$ are $q$ and $q-1$.

Each part of $F$ spans one edge per pair and two more per interior pair, hence $2h+2+3g=3y-h-1=(3/7+o(1))q$ edges.
Each full row or column has only $O(h+1)$ cells with a prescribed or omitted edge.
Indeed, a matched index occurs in a bounded number of prescriptions, and each unmatched full index occurs in at most $2h+O(1)$ chosen cells, each responsible for a bounded number of edges.
Thus each vertex has at least $N-O(h+1)$ distinct neighbors across the partition.
Lemma~\ref{lem:color} completes the packing.
There is one omitted $M$ edge per matched row and two more in each row indexed by $\pi$.
Since each pair contributes two cycles of type $\mathrm{II}$, \eqref{eq:bc} yields
\[
 p=(q+1)^2-(7y-1+2g)-4(2h+2+g)=q^2+y_0.
\]

\pagebreak[8]
%\medskip
\noindent \textbf{Case 2}. $r=1$.

Let $y=y_1$, $h=3q-5y$, and choose $1\le u\le v$ as in Lemma~\ref{lem:integer}, with $2u+v=h$.
The integer $g=2y-q=(q-2h)/5$ is positive for large $q$, and~\eqref{eq:integer} implies
\[
 g\le (u+1)(v-1)+1=uv+v-u.
\]
Choose $N=q$ and $K=q-1$, and add two rows $x,z$ containing only $c_x,c_z$, respectively.
Thus $|C|=q+2$ and $|A|=|B|=|D|=q$.
Choose $u$ of the $v$ unmatched columns and assign them bijectively to the $u$ unmatched full rows.
We call these $u$ columns special.
For an unmatched column $s$, let $\tau$ denote its assigned row if $s$ is special, and any unmatched full row otherwise.

We will use several copies of the following table.
Each copy uses five new matched indices, denoted locally by $0,1,2,3,4$.
Here $\lambda$ is an unmatched full row or $x$, and $\kappa$ is a full row outside the copy.
In every copy omit $M_{ii}$ for $0\le i\le4$.
\begin{equation}\label{eq:five}
\begin{array}{c@{\quad}ccccc}
\toprule
 i&0&1&2&3&4\\
\midrule
 P_i&\mathrm{IV}(\kappa,s)&\mathrm{I}(s,0,0)&\mathrm{III}(3,z,3)&\mathrm{III}(3,\lambda,3)&\mathrm{III}(2,z,2)\\
 S_i&\mathrm{II}(1,s,\lambda)&\mathrm{I}(0,0,\lambda)&\mathrm{I}(\lambda,4,4)&\mathrm{IV}(2,2)&\mathrm{I}(1,1,\lambda)\\
\bottomrule
\end{array}
\end{equation}

For each special $s$, use one copy with $\lambda=x$ and replace four entries by
\begin{equation}\label{eq:modified}
\begin{aligned}
 P_0&=\mathrm{II}(3,z,s),& P_1&=\mathrm{I}(s,\tau,0),\\
 P_2&=\mathrm{III}(2,x,s),& S_3&=\mathrm{I}(z,s,\tau).
\end{aligned}
\end{equation}
In this copy $\kappa$ is unnecessary.
Denote its row $0$ by $k_s$.
For each nonspecial $s$, choose one new matched index $i$ and one additional matched row $k_s$.
Prescribe
\begin{equation}\label{eq:extra}
 P_{k_s}=\mathrm{II}(i,z,s),\quad S_i=\mathrm{I}(z,s,\tau),\quad \text{and}\quad  P_i=\mathrm{III}(i,x,i),
\end{equation}
and omit $M_{ii}$ and $R_{k_s s}$.

Finally, distribute $g$ unmodified copies of~\eqref{eq:five} among the $v$ unmatched columns.
For fixed $s$, choose distinct values of $\lambda$ from the unmatched full rows and $x$, and independently choose distinct values of $\kappa$ from the unmatched full rows and $k_s$.
For special $s$, exclude $x$ from the first list and $\tau$ from the second.
The choices in the two lists may be paired arbitrarily.
Since the lists have the same size, we can use up to $u$ copies for each special $s$ and $u+1$ copies for each nonspecial $s$.
This allows $u^2+(v-u)(u+1)=uv+v-u\ge g$ copies.
We omit no further edges.

We first verify the numbers of rows and columns.
There are $5g+5u+(v-u)=q-v$ matched columns, since $5g=q-2(2u+v)$.
The additional $v-u$ rows in~\eqref{eq:extra} bring the number of matched rows to $q-u$.

For disjointness and condition (i), we list the cells used in an unmodified copy, with the color of each edge indicated by its row in the display.
\begin{equation}\label{eq:edgesfive}
\begin{array}{c@{\qquad}ccc}
\toprule
 &L&M&R\\
\midrule
P_0&\kappa s&0s&-\\
P_1&1s,0s,00&10&-\\
P_2&23&z3&z3,23\\
P_3&33&\lambda3&\lambda3,33\\
P_4&42&z2&z2,42\\
S_0&-&1s,\lambda s,\lambda0&10\\
S_1&-&\lambda1&01,00,\lambda0\\
S_2&-&42&\lambda2,\lambda4,44\\
S_3&-&23&22\\
S_4&-&\lambda4&14,11,\lambda1\\
\bottomrule
\end{array}
\end{equation}
For the check in matched rows, the $L$ edge at $00$ has its $M$ edge omitted, and the $M$ edge at $0s$ belongs to $P_0$.
If $\kappa$ is matched, then $\kappa=k_s$ and $M_{k_s s}$ belongs to $P_{k_s}$.
The $M$ edges at $1s,42,23$ have their $L$ edges in $P_1,P_4,P_2$, respectively.
In matched columns the $M$ and $R$ edges at $z3,\lambda3,z2$ have the same color in each cell.
At $10,\lambda0,\lambda1,\lambda4,42,23$ one of the two edges has the color of the column chord.
The remaining $R$ edges either have that color or lie on the diagonal, where $M$ is omitted.

In the modified copy replace the four rows of~\eqref{eq:edgesfive} corresponding to~\eqref{eq:modified} by
\[
\begin{array}{c@{\qquad}ccc}
\toprule
 &L&M&R\\
\midrule
P_0&03&z3,zs,0s&-\\
P_1&1s,\tau s,\tau0&10&-\\
P_2&22&x2&xs,2s\\
S_3&-&\tau3&z3,zs,\tau s\\
\bottomrule
\end{array}
\]
Here $\tau$ is unmatched, and at $x2,z3$ the $R$ edges belong to $S_2,S_3$, respectively.
In column $s$ there is no chord, and rows $x,z,\tau$ have none either.
The new $L$ edges in matched rows occur at $03$ and $22$ and belong to $P_0$ and $P_2$, respectively.
The new $M$ edge at $\tau3$ has color $S_3$, as required.
For~\eqref{eq:extra}, $P_{k_s}$ uses $L_{k_s i},M_{zi},M_{zs},M_{k_s s}$, while $S_i$ uses $R_{zi},R_{zs},R_{\tau s},M_{\tau i}$.
The cycle $P_i$ uses $L_{ii},M_{xi},R_{xi},R_{ii}$.
Thus $M_{zi}$ has its $R$ edge in $S_i$, the two edges at $xi$ belong to $P_i$, and $M_{ii}$ is omitted.
This proves (i).

Within each display the entries in each of the three arrays are distinct.
Different copies use different new indices, so an overlap can occur only in column $s$ outside the new rows of an unmodified copy.
There the unmodified copies use $L_{\kappa s}$ and $M_{\lambda s}$, with distinct row indices in each list.
The modified copy already uses $L_{\tau s}$ and $M_{xs}$, which explains the two exclusions for special $s$.
The edge $M_{zs}$ cannot recur because $\lambda\ne z$.
Only~\eqref{eq:modified} or~\eqref{eq:extra} prescribes $R$ edges in column $s$, and none of these is omitted.

We now compute the pairs in~\eqref{eq:balance}.
An unmodified copy, including its diagonal omissions, contributes $(0,1)$ to each of its five rows and $(2,3)$ to each of its five columns, and zero elsewhere.
For clarity, the counts in~\eqref{eq:edgesfive} are
\[
\begin{array}{c@{\quad}ccccc@{\qquad}ccccc}
\toprule
&\multicolumn{5}{c}{\text{row}}&\multicolumn{5}{c}{\text{column}}\\
i&0&1&2&3&4&0&1&2&3&4\\
\midrule
L&2&1&1&1&1&1&0&1&2&0\\
M&2&3&2&1&2&3&2&3&4&2\\
R&2&3&2&1&2&3&3&4&4&3\\
I&1&0&0&0&0&0&0&1&1&0\\
\bottomrule
\end{array}
\]
For the outside rows, the $M$ and $R$ counts agree at $\lambda$ and $z$, and the $L$ edge at $\kappa$ contributes one incidence within $A$ there.
At $s$ there are three $L$ and three $M$ edges.
By~\eqref{eq:changes}, replacing $P_0,P_2,S_3$ as in~\eqref{eq:modified} adds $(0,2)$ at row $0$ and $(2,4)$ at column $s$, with no other change.
The replacement of $P_1$ transfers the increase $(0,2)$ from row $0$ to row $\tau$.
For~\eqref{eq:extra} the cycles alone contribute $(1,1)$ at row $k_s$, $(-1,1)$ at row $i$, $(1,3)$ at column $i$, and $(2,2)$ at column $s$.
The omissions of $M_{ii}$ and $R_{k_s s}$ bring both rows to $(0,1)$ and both columns to $(2,3)$.

Each unmatched full row is assigned to exactly one special column.
Hence the final row pairs are $(0,1)$ on matched rows, $(0,2)$ on unmatched full rows, and $(0,0)$ at $x,z$.
The column pairs are $(2,4)$ on special columns and $(2,3)$ elsewhere.
Thus (ii) holds and the degrees in $F$ are $q-1$ and $q-2$.
Each unmodified copy contributes one edge within each part of $F$, and there are no other such edges.
Hence each part spans $g=q/5+O(\sqrt q)$ edges.
For fixed $s$ each outside row is used at most once as $\kappa$ and once as $\lambda$, and at most $u+1$ unmodified copies use $s$.
Thus each full row or column has only $O(u+v)=O(\sqrt q)$ cells with a prescribed or omitted edge.
Lemma~\ref{lem:color} completes the packing.

There is one omitted $M$ edge per matched column.
Each unmodified copy contains one cycle of type $\mathrm{II}$, each modified copy contains two, and~\eqref{eq:extra} contains one.
Thus $t=g+2u+(v-u)=g+u+v$.
By~\eqref{eq:bc}, the packing has $p=q(q+2)-(q-v)-2(g+u+v)$ cycles.
Since $g=2y-q$ and $2u+v=3q-5y$, this number equals $q^2+y_1$.
$\hfill\qed$

\subsection{The case \texorpdfstring{$r=3$}{r = 3}}

\noindent\textbf{Proof of the lower bound of Theorem \ref{thm:main} when $r=3$}.
We use $q+1$ full rows, $q$ full columns, a row $o$ containing only $c_o$, and a column $\ast$ containing only $d_{\ast}$.
Thus
\[
 (|A|,|B|,|C|,|D|,|E|)=(q+1,q,q+2,q+1,q-1).
\]
Every full row has a chord, and a column $j$ has a chord precisely when we prescribe $S_j$.
Whenever we introduce a row or a column, its index differs from all earlier indices on the same side.

We first describe two choices of cycles that occur several times in the construction.
For distinct rows $\eta,\theta$ and a column $k$ without a chord, let $T(\eta,\theta,k)$ denote the following choice on a new full row and a new full column, both indexed by $i$.
We prescribe
\[
 P_i=\mathrm{III}(i,\eta,i)=a_i b_i c_\eta d_i c_i
 \quad \text{and}\quad 
 S_i=\mathrm{I}(\theta,k,i)=d_i c_\theta d_k c_i b_i.
\]
This choice also works for $k=\ast$, since neither cycle requires a vertex of $B$ in column $k$.
For a full row $\alpha$ and two possibly equal full columns $j,k$ such that $k$ has no chord, let $H(\alpha,j,k)$ consist of
\[
 T(\alpha,o,k),\quad T(o,\alpha,k),\quad \text{and}\quad  P_\alpha=\mathrm{II}(i,o,j),
\]
where $i$ is the new index in the first choice of $T$.
Each occurrence of $T$ uses a different new index.

Choose integers $b,\delta,g$ such that
\[
 q=3b+1+5\delta+10g,\qquad 2\le b\le 6,\qquad \delta\in\{0,1\}.
\]
The congruence $3b+1\equiv q\pmod 5$ determines $b$, and the parity of $(q-3b-1)/5$ determines $\delta$.
In particular, $g$ is a nonnegative integer for sufficiently large $q$.
We partition the full columns into one group of $3b+1$ columns, one group of five columns if $\delta=1$, and $g$ groups of ten columns.
Different groups have disjoint sets of full rows and disjoint sets of full columns.
We use the same letters for indices in different groups, with only $o$ and $\ast$ common to the groups.

In each group we choose two full rows $\alpha,\beta$ and a full column $j$.
We prescribe
\[
 H(\alpha,j,k)\quad\text{and}\quad P_\beta=\mathrm{IV}(\alpha,j),
\]
where $k=j$ except in the group of five columns.
The following list specifies the remaining cycles containing chords and all the edges to be omitted.
\begin{enumerate}
\item In the group of $3b+1$ columns, we add $T(o,\beta,\ast)$.
For each $h\in\{2,\ldots,b\}$, we choose a new full row and column indexed by $h$ and add $H(h,h,h)$.
We omit $L_{\beta j}$, $L_{\beta 2}$, and $L_{hh}$ for $3\le h\le b$.
\item If $\delta=0$, we omit $R_{o\ast}$.
If $\delta=1$, we use a full column $k\ne j$ in the group of five columns and add
\[
 T(o,\beta,\ast)\quad\text{and}\quad S_j=\mathrm{III}(\beta,k,\beta).
\]
We omit $R_{oj}$, $R_{\alpha j}$, and $M_{\alpha k}$ in this group.
\item In each group of ten columns, we choose two more full rows $s,\lambda$ and three more full columns $s,k',l$.
We add
\[
 \begin{gathered}
 T(o,s,l),\qquad T(o,\beta,l),\qquad T(o,\lambda,k'),\qquad T(o,\beta,k'),\\
 P_s=\mathrm{III}(s,o,s),\qquad S_s=\mathrm{II}(\lambda,j,s),\qquad P_\lambda=\mathrm{I}(j,\beta,k').
 \end{gathered}
\]
We omit $L_{sj}$, $M_{\beta k'}$, and $M_{\beta l}$.
\end{enumerate}

We first check the numbers of rows and columns.
Each occurrence of $H$ introduces two full rows and two full columns in addition to the indices in its arguments.
In the first group, the $b$ occurrences of $H$, the additional choice of $T$, and the $b-1$ indices $h$ account for $2b+1+(b-1)=3b$ full rows and as many full columns.
Including rows $\alpha,\beta$ and column $j$, we have $3b+2$ full rows and $3b+1$ full columns.
The group of five uses two specified rows, two specified columns, and three new indices from the three occurrences of $T$.
Each group of ten uses four specified rows, four specified columns, and six new indices from the six occurrences of $T$.
Thus the groups use exactly $q+1$ full rows and $q$ full columns.

By \eqref{eq:balance}, we need the pair $(M-R,L-I)$ on each full row to be $(-1,1)$ or $(-1,2)$ and the pair $(M-L,R-I)$ on each full column to be $(1,3)$ or $(1,4)$.
Indeed, the corresponding degrees in $F$ are $q-(L-I)$ and $q+2-(R-I)$, and $K=q-1$.
At $o$ we need only $M-R=-1$, and at $\ast$ we need only $R=3$ or $4$, since no edge of $F$ lies inside $D$.

We check condition~(i) and compute the two pairs from \eqref{eq:patterns} and \eqref{eq:changes}.
The following table lists the cells used by $T(\eta,\theta,k)$.
\[
\begin{array}{c@{\qquad}ccc}
\toprule
 &L&M&R\\
\midrule
 P_i& ii&\eta i&\eta i,ii\\
 S_i& -&ii&\theta i,\theta k,ik\\
\bottomrule
\end{array}
\]
At $(i,i)$ the three colors are $P_i,S_i,P_i$ in this order.
At $(\eta,i)$ the two edges $M_{\eta i}$ and $R_{\eta i}$ belong to $P_i$.
If $\eta\ne o$, this occurrence of $T$ is the first one in $H(\eta,j,k)$, where $L_{\eta i}$ belongs to $P_\eta$.
The edge $R_{\theta i}$ belongs to $S_i$, and column $k$ has no chord.
The new row and column have pairs $(-1,1)$ and $(1,3)$, respectively.
Row $\theta$ gains $(-2,0)$, column $k$ gains $(0,2)$, and the two edges at $(\eta,i)$ have no effect on the pair at $\eta$.

In $H(\alpha,j,k)$ the additional cycle $P_\alpha$ uses
\[
 L_{\alpha i},\quad M_{oi},\quad M_{oj},\quad M_{\alpha j}.
\]
The edge $R_{oi}$ belongs to $S_i$, and $L_{\alpha i}$ and $M_{oi}$ cancel in the difference $M-L$ at $i$.
The change in $M-R$ is $-2+1=-1$ at $\alpha$ and $-2+2=0$ at $o$.
Consequently $H(\alpha,j,k)$ contributes $(-1,1)$ at $\alpha$, $(2,0)$ at $j$, and $(0,4)$ at $k$, with the last two contributions added when $j=k$.
The only edges of $H(\alpha,j,k)$ outside its two new rows and two new columns are $R_{ok},R_{\alpha k},M_{oj}$, and $M_{\alpha j}$.

The cycle $P_\beta$ uses $L_{\alpha j}$ and $M_{\beta j}$ and contributes the edge $a_\alpha a_\beta$ to $F$.
Since $M_{\alpha j}$ has color $P_\alpha$, condition~(i) holds at $(\alpha,j)$.
The increase in $L$ at $\alpha$ cancels the increase in $I$, so the pair at $\alpha$ remains $(-1,1)$.
The pair at $\beta$ is now $(1,-1)$, and $M-L$ at $j$ is still two.

In the first group, $T(o,\beta,\ast)$ decreases $M-R$ at $\beta$ by two, and the omissions of $L_{\beta j}$ and $L_{\beta 2}$ increase $L-I$ there by two.
Thus the pair at $\beta$ is $(-1,1)$.
Row $2$ has pair $(-1,1)$, and each row $h$ with $3\le h\le b$ has pair $(-1,2)$ because $L_{hh}$ is omitted.
Each column in $\{j,2,\ldots,b\}$ has no chord and has just one omitted $L$ edge, so its pair is $(1,4)$.

In the group of five, $S_j$ uses $R_{\beta j},L_{\beta j},L_{\beta k}$, and $M_{\beta k}$.
At $(\beta,j)$ both $L_{\beta j}$ and $R_{\beta j}$ have color $S_j$, and $M_{\beta j}$ has color $P_\beta$.
The other two prescribed $M$ edges in column $j$ are $M_{oj}$ and $M_{\alpha j}$, and their corresponding $R$ edges are omitted.
Thus condition~(i) holds, and columns $j,k$ have pairs $(3-2,3)$ and $(2-1,4)$, respectively.
At $\beta$, the choice $T(o,\beta,\ast)$ decreases $M-R$ by two, while $S_j$ adds one $M$ edge, one $R$ edge, and two $L$ edges.
The resulting pair is $(-1,1)$.
The omissions of $R_{\alpha j}$ and $M_{\alpha k}$ cancel at $\alpha$.
Whether $\delta=0$ or $1$, exactly one $R$ edge is omitted at $o$, and all other contributions to $M-R$ there cancel.
The column $\ast$ receives two $R$ edges from each of $1+\delta$ occurrences of $T$ and has $1-\delta$ omitted $R$ edges, so $R=3+\delta$.

In a group of ten, the three cycles in addition to the choices of $T$, $H$, and $P_\beta$ use the following cells.
\[
\begin{array}{c@{\qquad}ccc}
\toprule
 &L&M&R\\
\midrule
 P_s&ss&os&os,ss\\
 S_s&-&\lambda j,sj,ss&\lambda s\\
 P_\lambda&\lambda j,\beta j,\beta k'&\lambda k'&-\\
\bottomrule
\end{array}
\]
The edges $M_{\lambda j}$ and $M_{ss}$ of $S_s$ correspond to $L_{\lambda j}$ in $P_\lambda$ and $L_{ss}$ in $P_s$, respectively.
At the remaining $M$ edge of $S_s$, namely $M_{sj}$, the edge $L_{sj}$ is omitted.
The edge $L_{\beta j}$ is accompanied by $M_{\beta j}$ in $P_\beta$, and $M_{\beta k'}$ is omitted.
In column $s$ both edges at $(o,s)$ belong to $P_s$, while $M_{ss}$ and $R_{\lambda s}$ belong to $S_s$.
This verifies condition~(i).
The four additional choices of $T$ decrease $M-R$ by two at each of $s,\lambda$ and by four at $\beta$.
Including the omitted edges, we obtain
\[
\begin{array}{ccc@{\qquad\qquad}ccc}
\toprule
 \text{row}& M-R&L-I &\text{column}&M-L&R-I\\
\midrule
 s&-2-1+2&2&j&2+2-3&4\\
 \lambda&-2+1-1+1&1&s&2-1&3\\
 \beta&1-4+2&-1+2&k'&2-1&4\\
 &&&l&1-0&4\\
\bottomrule
\end{array}
\]
Consequently condition~(ii) holds, and every vertex of $F$ has degree $K$ or $K-1$.

The lists above also verify that the prescribed edges are distinct and that none is omitted.
Indeed, the only edge of $T(\eta,\theta,k)$ outside its new row and column is $R_{\theta k}$, and the pairs $(\theta,k)$ used for these edges are distinct.
The extra edges $L_{\alpha i}$ and $M_{oi}$ in $H(\alpha,j,k)$ differ from all the edges of $T(\alpha,o,k)$ in column $i$.
All remaining entries in the lists lie outside the rows and columns introduced by $T$ and have different positions or different cells.
The only edge outside $E$ that could occur in two different groups is $R_{o\ast}$, which no group uses.

Each full row or column has only $O(1)$ cells with a prescribed or omitted edge, since $b\le 6$ and it belongs to only one group.
Every other cell on a full row and a full column yields an edge between the corresponding vertices in $A$ and $D$.
Thus all vertices of $F$ except possibly $d_\ast$ have at least $q-O(1)$ distinct neighbors in the opposite part.
Only $P_\beta$ contributes an edge inside $A$ in each group, so $A$ spans $1+\delta+g=q/10+O(1)$ edges, and $D$ spans none.
Lemma~\ref{lem:color} now completes the packing.

Each occurrence of $H$ contains one cycle of type $\mathrm{II}$, and each group of ten contains one more such cycle, namely $S_s$.
Thus $t=b+\delta+2g$, and the number of omitted $M$ edges is $L_{BC}=\delta+2g$.
By \eqref{eq:bc},
\[
 p=q(q+2)-2b-3\delta-6g\quad \text{and}\quad 
 5(p-q^2)=7q+1-(b-2).
\]
Since $0\le b-2\le4$, we obtain $p=q^2+\lfloor(7q+1)/5\rfloor$, as required. $\hfill\qed$

\section{The upper bound}\label{sec:upper}

We first outline the proof of the upper bound.
In Section~\ref{sub:structure}, we use the stability theorem of Balogh, Liebenau, Mattos, and Morrison~\cite{BLMM} to obtain a partition of the vertices into five classes.
We then reduce the proof of the upper bound to estimating the sizes of these classes and the difference between the number of chords and the number of missing edges between consecutive classes.
In Section~\ref{sub:reduced}, we derive local counting estimates by examining which edges must be missing at the endpoints of chords to avoid multicolored triangles.
In Section~\ref{sub:sizes}, we use these estimates and parity arguments to further restrict the sizes of the five vertex classes.
Finally, in Sections~\ref{sub:upper24}, \ref{sub:upper01}, and~\ref{sub:upper3}, we prove the upper bounds for $r\in\{2,4\}$, $r\in\{0,1\}$, and $r=3$, respectively.

\subsection{The asymptotic structure of extremal graphs}\label{sub:structure}

Let $G$ be the union of the cycles in an extremal $C_5$ packing on $n=5q+r$ vertices with no multicolored triangle.
We call this packing the original packing.
The following estimates follow from the structure theorem of Balogh, Liebenau, Mattos, and Morrison and the degree and class size estimates in its proof~\cite{BLMM}.
%In the arXiv version of~\cite{BLMM}, these estimates appear in Lemmas 3.5, 4.3, and 4.4.
%\footnote{Their proof uses the triangle removal lemma of Ruzsa and Szemerédi~\cite{RS} and a stability theorem of Erdős, Győri, and Simonovits~\cite{EGS}. For another proof of the graph removal lemma, see Fox~\cite{Fox}.}

\begin{lemma}[Balogh, Liebenau, Mattos, and Morrison~\cite{BLMM}]\label{lem:structure}
Let $\delta>0$ and let $n=5q+r$ be sufficiently large.
Suppose that $G$ is the union of $\ex_{C_5}(C_3,n)$ edge-disjoint, distinctly colored copies of $C_5$ on $n$ vertices and contains no multicolored triangle.
Let $A_1,\ldots,A_5$ partition $V(G)$ so as to maximize the number of ordinary edges, with indices modulo five.
Then $q-15<|A_i|\le q+64$ for every $i$, and at most $2n/5+\delta n$ edges of $G$ are not ordinary.
Every $v\in A_i$ has degree at most $2n/5+\delta n$ and at most $\delta n$ neighbors in each $A_j$ with $j\notin\{i-1,i+1\}$.
\end{lemma}

Fix such a partition.
For a class $X$, let $x_X=|X|-q$, and abbreviate $x_{A_i}$ to $x_i$.
Let $\mathcal M$ be the set of edges that are not ordinary, including for now any edges within a class.
Let $\mathcal L$ be the set of missing ordinary edges, that is, the pairs between consecutive classes that are not used by the packing.
Denote their sizes by $m=|\mathcal M|$ and $\ell=|\mathcal L|$.
For a vertex $v$, let $\mu(v)$ be its degree in $\mathcal L$ and $\mu_X(v)$ the number of these missing edges from $v$ to $X$.
For consecutive classes $X,Y$, let $e_{XY}$ and $L_{XY}$ count the used and missing edges in $XY$, respectively.

Since $\delta$ is arbitrary and at most three classes contribute to the degree of any vertex in $\mathcal M$, Lemma~\ref{lem:structure} implies
\[
 x_i=O(1),\quad m\le2q+o(q),\quad
 \max_v d_{\mathcal M}(v)=o(q),\quad \text{and}\quad  \max_v d_G(v)\le2q+o(q).
\]
Let $p=q^2+y$ denote the size of the packing under consideration and let $\rho=\sum_{i=1}^5 x_ix_{i+1}$.
Since $\sum_i x_i=r$, counting the edges in the $p$ cycles yields
\begin{equation}\label{eq:total}
 5p=\sum_{i=1}^5 |A_i||A_{i+1}|-\ell+m\quad \text{and}\quad  m-\ell=5y-2rq-\rho.
\end{equation}
Thus, to obtain an upper bound on $p$, it suffices to bound the sizes of the five classes and the difference $m-\ell$.

In the original packing, Section~\ref{sec:lower} yields $y\ge y_r=\gamma_r q+O(\sqrt q)$.
Since $\min_r(5\gamma_r-2r)=5/7$, we have $m-\ell\ge3q/5$ for large $q$ and hence $\ell=O(q)$.

We call $A_i$ odd or even according to the parity of $|A_{i-1}|+|A_{i+1}|$, the degree of its vertices in the complete blowup.
There are an even number of odd classes since these five sums add to $2n$.
Let $\mathcal O$ be their union, and for an edge set $F$ let $\partial F$ be the set of vertices of odd degree in $F$.
Every degree in the packing is even, so
\begin{equation}\label{eq:parity}
 \partial\mathcal L=\mathcal O\mathbin{\triangle}\partial\mathcal M,
\end{equation}
where $\triangle$ denotes symmetric difference.

A cycle of the packing with only ordinary edges meets every class once.
Indeed, its five steps around the classes are $+1$ or $-1$ and sum to a multiple of five, so all have the same sign.
We call a cycle consisting entirely of ordinary edges a transversal.
The type of a chord is the unordered pair of classes containing its endpoints.

\begin{lemma}\label{lem:matching}
In the original packing, $\mathcal M$ is a matching of chords and $m\le2q+O(1)$.
There are two chord types involving four distinct classes that together contain all but $O(\sqrt q)$ chords.
If $m\ge(1+\varepsilon)q$ for some fixed $\varepsilon>0$, the number of exceptions is $O(1)$.
\end{lemma}

\begin{proof}
First consider any matching of chords in $\mathcal M$.
Call the two endpoints of a matching edge mates.
Suppose a transversal contains an endpoint $x$ of a matching edge $xz$ but omits $z$.
Let $w$ be its vertex in the class consecutive to both endpoint classes.
If $zw$ is present, it cannot belong to this transversal, so the triangle $xzw$ forces $zw$ to have the color of $xz$.
The ordered pair $(z,w)$ determines $x$ as the mate of $z$ and then determines the transversal by its edge $xw$.
There are at most $2\ell$ orders of missing edges and at most two choices of a present edge of this kind per matching edge, one at each end.
Thus there are at most $2\ell+2m$ such incidences of endpoints and transversals.

Consider two chord types with a common class.
The other two classes are consecutive.
Choosing one matching edge of each type determines a distinct pair of vertices in these other classes.
At most $\ell+5m$ such pairs are missing or lie on cycles other than transversals, since at most $m$ cycles contain an edge of $\mathcal M$.
Each remaining pair lies on a transversal that omits at least one of the two distinct mates in the common class.
For the fixed types the transversal determines the pair.
Thus the product of the numbers of matching edges of the two types is $O(q)$.
Consequently, any types with more than $C\sqrt q$ matching edges, for a sufficiently large constant $C$, involve disjoint classes.
There are at most two such types, and if there are fewer we can complete the choice to two disjoint types.
If the matching has at least $(1+\varepsilon)q$ edges, its two largest types both have size $\Omega(q)$, since there are only five types and each has size at most $q+O(1)$.
Every other type meets one of these two, so the product bound reduces its size to $O(1)$.

It remains to prove that $\mathcal M$ itself is a matching of chords.
We first show that an edge within a class or two chords sharing an endpoint force at least $q-o(q)$ distinct vertices to miss an ordinary edge to one of the at most three endpoints.
For any edge $uv$, a common neighbor outside the cycle of $uv$ forms a monochromatic two-edge path from $u$ to $v$.
Indeed, neither edge of the path has the color of $uv$.
Different such neighbors yield different colors, since otherwise one cycle of length five would contain a cycle of length four.

If $u,v$ are in the same class, the two adjacent classes contain $2q+O(1)$ possible common neighbors.
At most $d_G(u)/2+O(1)\le q+o(q)$ are common neighbors, since each color at $u$ uses two edges there.
If $uv,uw$ are chords of the same type, consider the class consecutive to both endpoint classes.
A common neighbor of $u,v,w$ there, outside the two chord cycles, would have three incident edges of one color.
Thus all but $O(1)$ vertices of this class miss a required edge.
If the two chords have different types, their two common neighbor classes are distinct.
A color used for both a path $uav$ and a path $ubw$ must contain $v a u b w$ and hence the edge $vw$.
At most one color can occur twice.
Again at most $d_G(u)/2+O(1)$ of the $2q+O(1)$ candidates are common neighbors of the respective endpoints.

Temporarily disregard the edges of $\mathcal M$ incident with any vertex $v$ for which $\mu(v)\ge q/4$.
We do not change the packing.
There are $O(1)$ such vertices since $\sum_v\mu(v)=2\ell=O(q)$, so we disregard only $o(q)$ edges.
The remaining edges form a matching of chords.
Otherwise the preceding argument would yield an endpoint with missing degree at least $(q-o(q))/3>q/4$.

Suppose that $\mathcal M$ was not a matching of chords.
From the vertices found above, choose a set $T$ of size $q-o(q)$ disjoint from the fixed endpoints and one witnessing missing edge at each vertex of $T$.
These edges are distinct, so $m\ge\ell+3q/5\ge |T|+3q/5$.
The remaining matching therefore has two types of linear size.
Let $W$ be the union of their four classes.
All but $o(q)$ edges of $\mathcal M$ form a matching on $W$, whence
\[
 |W\triangle\partial\mathcal M|\le4q-2m+o(q).
\]
Indeed, the matching covers $2m-o(q)$ vertices of $W$, and each other edge changes at most two parities.
The selected missing edges have odd degree set $T$ up to the fixed endpoints.
Thus $|T\triangle\partial\mathcal L|\le 2(\ell-|T|)+O(1)$.
The union $\mathcal O\triangle W$ consists of an even number of classes, so it is empty or has size at least $2q-O(1)$.
In either case, by~\eqref{eq:parity},
\[
 q-o(q)\le |(\mathcal O\triangle W)\triangle T|
 \le 4q-2m+2(\ell-|T|)+o(q).
\]
As $|T|=q-o(q)$, this implies $m-\ell\le q/2+o(q)$, a contradiction.
The type bounds now hold for $\mathcal M$ itself.
If $m>3q/2$, the two largest types contain all but $O(1)$ chords and each has size at most $q+O(1)$.
This also proves $m\le2q+O(1)$.
\end{proof}

Let $U_X$ denote the number of unmatched vertices in a class $X$, and let $U$ be their total over the odd classes.
If $w$ vertices outside $\mathcal O$ are matched, then $2m=|\mathcal O|-U+w$.
By~\eqref{eq:parity}, precisely $U+w$ vertices have odd missing degree.
Hence $2\ell=U+w+2\sum_v\lfloor\mu(v)/2\rfloor$, and therefore
\begin{equation}\label{eq:odd}
 m-\ell=\frac{|\mathcal O|}{2}-U-\sum_v\left\lfloor\frac{\mu(v)}2\right\rfloor
 \quad \text{and}\quad  \frac{|\mathcal O|}{2}\le m+\ell.
\end{equation}
Equations~\eqref{eq:total}, \eqref{eq:parity}, and~\eqref{eq:odd} remain valid after any cycles are deleted and the counts are updated.

Renumber the classes cyclically, reversing their order if necessary, so that $(A_1,A_2,A_3,A_4,A_5)=(A,B,C,D,E)$ and the two types in Lemma~\ref{lem:matching} are $AC$ and $BD$.
Indeed, once the class outside the two types is labeled $E$, the only two disjoint chord types on the other four classes are $AC$ and $BD$.
Delete every cycle containing a chord of type $AD$, $BE$, or $CE$.
This may also remove a chord of type $AC$ or $BD$.
We call the remaining packing the reduced packing.
Unless otherwise specified, we evaluate all counts in the packing under consideration.
In the reduced packing we have $y\ge y_r-O(\sqrt q)$, since each deleted cycle contains at least one exceptional chord.

\subsection{Local counting estimates}\label{sub:reduced}

We use $P_i,S_j$ as in Section~\ref{sub:complete}, with the matched pairs indexed by $a_ic_i$ and $b_jd_j$.
Each cycle contains at most two chords, since they form a matching.
If it contains two, the ordinary paths between them have lengths one and two.
The single ordinary edge cannot join two chords of the same type.
For chords of different types it lies in $AB$, $BC$, or $CD$.
Only $BC$ leaves two endpoints with a common adjacent class, namely $A,D$ with common adjacent class $E$.
Thus the cycle has the form $acbde$.
If the only chord is $a_ic_i$, the four ordinary steps from $A$ to $C$ sum to two modulo five.
Their sum is even and lies between $-4$ and $4$, so it equals two.
The position of the unique backward step yields precisely the four types in~\eqref{eq:patterns}.
Reflection deals with a single $BD$ chord.

We refer to $A,D$ as the outer classes and $B,C$ as the inner classes.
For each $X\in\{A,B,C,D\}$, let $I$ be the class consecutive to both classes of its chord type, and $J$ the other class consecutive to $X$.
For clarity, the choices of $I,J$ are
\[
\begin{array}{c@{\quad}cccc}
 X&A&B&C&D\\
 \text{middle class }I&B&C&B&C\\
 \text{far class }J&E&A&D&E
\end{array}
\]
The same choices of $I,J$ hold for unmatched vertices of $X$.
Let $\Delta_X=|I|-|J|$.
At a vertex $v\in X$ we say a cycle makes a turn toward $I$ if both neighbors of $v$ on it lie in $I$.
We call this a middle turn, and a turn toward $J$ a far turn.
Denote their numbers at $v$ by $T_I(v),T_J(v)$, respectively.
The vertex $v$ is the center of the turn.
All turns at outer vertices are middle turns by~\eqref{eq:patterns}.
Let $T_A,T_D$ count the turns centered in $A,D$, respectively.

At each endpoint of a chord, we call the other edge of the chord color at that endpoint the leg of the chord.
A chord is outward if its outer leg goes to $E$, and inward if its inner leg goes to the far class of the inner endpoint.
In~\eqref{eq:patterns}, the chord is outward in type $\mathrm{IV}$, inward in type $\mathrm{III}$, and neither in types $\mathrm{I}$ and $\mathrm{II}$.
Both chords in $acbde$ are outward.
Let $m_A,m_D$ count the chords in $AC,BD$, and let $o_A,o_D$ count the outward ones there.
Thus $m=m_A+m_D$, and we denote $o_A+o_D$ by $\omega$.
As before, $t$ counts the cycles of type $\mathrm{II}$ in either orientation.
We will also use $L_s=L_{AB}+L_{CD}$ and $L_E=L_{AE}+L_{DE}$.

Counting the edges of each type yields
\begin{equation}\label{eq:counts}
\begin{aligned}
 e_{BC}&=p+2t,\\
 e_{AB}&=p-m_D+2T_A,& e_{CD}&=p-m_A+2T_D,\\
 e_{AE}&=p-m+2o_A,& e_{DE}&=p-m+2o_D.
\end{aligned}
\end{equation}
The first identity follows as in~\eqref{eq:bc}.
For $AB$, each transversal uses one edge.
A cycle with only an $AC$ chord uses one, plus two more if it turns in $A$.
A cycle with a $BD$ chord uses two if it turns in $A$ and zero otherwise.
For $AE$, each transversal uses one edge, a cycle of type $\mathrm{IV}$ starting in $A$ uses two, and a cycle with two chords uses one.
No other cycle uses an $AE$ edge.
Reflection proves the remaining identities.

For $v\in X$ let $\eta(v)=0$ if $v$ is unmatched, and let $\eta(v)=1$ or $-1$ according as its leg goes to $I$ or $J$ otherwise.
Counting the used edges from $v$ to $I$ minus those to $J$ yields
\begin{equation}\label{eq:degree}
 2\bigl(T_I(v)-T_J(v)\bigr)=\Delta_X-\eta(v)-\mu_I(v)+\mu_J(v).
\end{equation}
Indeed, a turn contributes $2$ or $-2$ to the difference and the two ordinary edges of a cycle going in opposite directions cancel.

\begin{lemma}\label{lem:mate}
Let $x\in X$ have mate $z$ in the reduced packing.
Among the middle turns at $x$, let $h$ count those whose cycle omits $z$.
Let $j_1$ count the cycles omitting $z$ that use exactly one edge from $x$ to $I$.
Then
\begin{equation}\label{eq:mate}
 T_I(x)+h+j_1\le\mu_I(z)+1,\quad h\le\mu_I(z),\quad \text{and}\quad 
 2h\le\mu(z)\ \text{ if $\mu(z)$ is even}.
\end{equation}
If $x$ is inner and $\mu(z)$ is even, then
\begin{equation}\label{eq:inner}
 \mu(x)+\mu(z)\ge\Delta_X-1+2\varepsilon+2\mu_J(x)+2T_J(x),
\end{equation}
where $\varepsilon=1$ if $xz$ is inward and $\varepsilon=0$ otherwise.
\end{lemma}

\begin{proof}
Let $Q$ consist of the vertices $w\in I$ for which $zw$ is missing or has the color of $xz$.
Then $|Q|\le\mu_I(z)+1$, since only one edge at $z$ besides $xz$ has this color.
If both neighbors of a middle turn at $x$ lie outside $Q$, the triangles on $xz$ force both edges from $z$ to those neighbors to have the color of the turn.
That color would contain a $4$-cycle, which is impossible.
Thus each middle turn uses at least one neighbor in $Q$.
A cycle omitting $z$ must use a vertex of $Q$ on every edge from $x$ to $I$, by the same triangle argument.
Hence a turn omitting $z$ uses two such neighbors and each of the $j_1$ cycles uses one.
The counted edges at $x$ are distinct, which proves the first inequality.
Since $2h\le\mu_I(z)+1$, integrality implies $h\le\mu_I(z)$ and, for even $\mu(z)$, also $2h\le\mu(z)$.

Every middle turn at an inner vertex occurs in type $\mathrm{II}$ or its reflection.
Its cycle omits the mate of its center, since the only outer vertex is matched to an inner vertex other than either center.
Thus $2T_I(x)\le\mu(z)$ when $\mu(z)$ is even.
Substituting $\eta(x)=1-2\varepsilon$ and $\mu_I(x)=\mu(x)-\mu_J(x)$ in~\eqref{eq:degree} proves~\eqref{eq:inner}.
\end{proof}

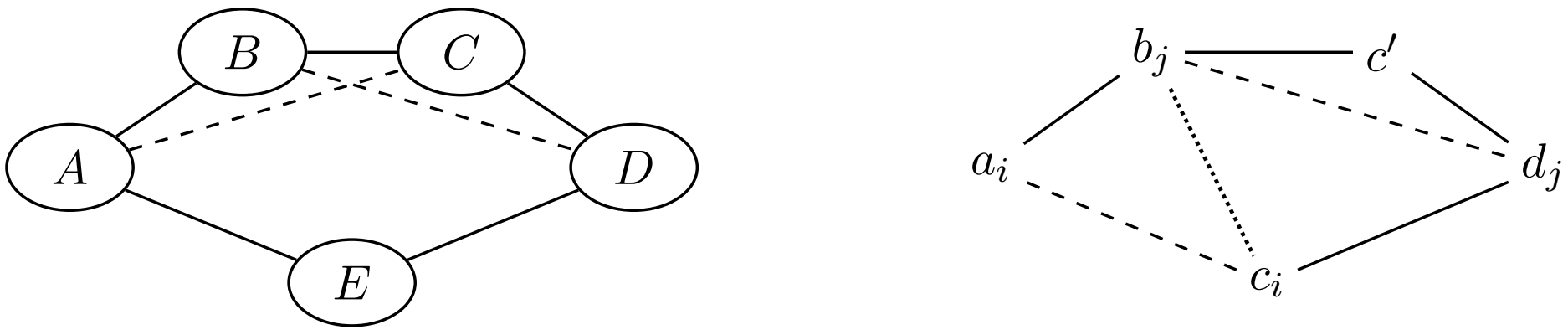
\begin{figure}[ht]
\centering
\begin{tikzpicture}[scale=.91,every node/.style={inner sep=2.5pt},line width=.65pt]
\foreach \x/\y/\name in {0/1/A,1.5/2/B,3.4/2/C,4.9/1/D,2.45/0/E}{
\node[draw,ellipse,minimum width=10mm,minimum height=6.8mm] (\name) at (\x,\y) {$\name$};}
\draw (A)--(B)--(C)--(D)--(E)--(A);
\draw[dashed] (A)--(C) (B)--(D);
\begin{scope}[xshift=8cm]
\foreach \x/\y/\name/\lab in {0/1/a/a_i,1.4/2/b/b_j,3.4/2/c/{c'},4.8/1/d/d_j,2.4/0/f/c_i}{
\node (\name) at (\x,\y) {$\lab$};}
\draw (a)--(b)--(c)--(d)--(f);
\draw[dashed] (f)--(a) (b)--(d);
\draw[densely dotted,line width=.9pt] (b)--(f);
\end{scope}
\end{tikzpicture}
\caption{The dashed lines indicate the two chord types and, on the right, the chords $a_ic_i$ and $b_jd_j$ in~\eqref{eq:forced}.
If the dotted edge is present, it has color $S_j$.}\label{fig:turn}
\end{figure}

If a cycle turns at $d_j$ and contains its mate $b_j$, it must have the form
\begin{equation}\label{eq:forced}
 P_i=a_i b_j c' d_j c_i .
\end{equation}
Indeed, the only other possibility for a turn in $D$ is a reflected cycle of type $\mathrm{I}$, whose only vertex in $B$ is matched to the other vertex in $D$.
As shown in Figure~\ref{fig:turn}, the turn in~\eqref{eq:forced} determines an inward chord $a_ic_i$.
Distinct turns of this form determine distinct chords, since the cycle of each such chord has just one outer turn.
If $b_jc_i$ is present, it has color $S_j$ by the triangle $b_jd_jc_i$, since $P_i$ already uses two edges at $b_j$.

If $b_jd_j$ in~\eqref{eq:forced} is outward, then
\begin{equation}\label{eq:strong}
 2T_B(c_i)\le\mu_B(a_i).
\end{equation}
In fact, each middle turn at $c_i$ omits $a_i$.
In the proof of Lemma~\ref{lem:mate} the only possible vertex of $Q$ with a present edge to $a_i$ is $b_j$.
But $b_jc_i$ is absent or has color $S_j$, and $S_j$ meets $E$ and hence has no middle turn at an inner vertex.
Thus both neighbors of each such turn miss their edges to $a_i$.
The reflected versions of~\eqref{eq:forced} and~\eqref{eq:strong} hold as well.

\begin{lemma}\label{lem:deleted}
Let $xy$ be a deleted chord of type $AD$, $BE$, or $CE$.
Its endpoints are unmatched in the reduced packing.
Every surviving two-edge path between them through their common adjacent class lies in one cycle of the reduced packing, and different such paths lie in different cycles.
For $AD$ all these cycles are transversals.
For $b_0e_0\in BE$ the only possible exceptions have the form $b_0ae_0a'c$, where $a'c$ is outward and $a'b_0$ is missing.
There are at most $\mu_A(b_0)$ exceptions, with the reflected bound for $CE$.
For each fixed deleted chord, the resulting transversals have distinct vertices in each of the other three classes.
\end{lemma}

\begin{proof}
The first assertion follows from Lemma~\ref{lem:matching}.
The original color of $xy$ was deleted.
Thus the two surviving edges of the triangle on $xy$ must have the same color.
Two such paths in one color would form a $4$-cycle.
A cycle meeting $E$ is a transversal, a cycle of type $\mathrm{IV}$ in either orientation, or a cycle with two chords.
For $AD$, the neighbors of the vertex in $E$ lie in different classes and both are unmatched, leaving only a transversal.
For $BE$, the path $b_0ae_0$ cannot lie in a cycle with two chords since $b_0$ is unmatched.
The only remaining possibility besides a transversal is $b_0ae_0a'c$.
If $a'b_0$ survived, the original triangle $a'b_0e_0$ would force it to have the color of $a'e_0$, producing a $4$-cycle in that color.
The vertices $a'$ are distinct since the edges $a'e_0$ are distinct.
Finally, each of the other three vertices on a transversal is adjacent on it to at least one of the fixed endpoints, so none can repeat.
\end{proof}

A matched pair is complete if both endpoints have missing degree zero, and incomplete otherwise.
The following lemma will be used for $r=2$ and $r=3$.

\begin{lemma}\label{lem:complete}
Suppose that $\Delta_B=1$ and that $b_jd_j$ is a complete pair in the reduced packing.
The leg at $b_j$ goes to $C$, and no cycle turns at $b_j$.
Suppose further that either $\Delta_D=3$, or $\Delta_D=1$ and $b_jd_j$ is outward.
Then exactly one cycle turns at $d_j$, and it has the form $P_i$ in~\eqref{eq:forced}.
The cycle $S_j$ contains $b_jc_i$ and has no second chord.
Every other cycle at $d_j$ is a transversal containing $b_j$.
If $\Delta_D=3$, the leg at $d_j$ goes to $C$.
\end{lemma}

\begin{proof}
At $b_j$, \eqref{eq:inner} rules out both an inward chord and a far turn.
Thus $\eta(b_j)=1$, and~\eqref{eq:degree} rules out a middle turn as well.
At $d_j$ we have $T_C(d_j)\le1$ by~\eqref{eq:mate} and $2T_C(d_j)=\Delta_D-\eta(d_j)$ by~\eqref{eq:degree}.
For $\Delta_D=3$ this forces $\eta(d_j)=1$ and $T_C(d_j)=1$.
For $\Delta_D=1$ an outward chord has $\eta(d_j)=-1$, again yielding one turn.

Now $h=j_1=0$ in~\eqref{eq:mate} at $d_j$.
The turn contains $b_j$ and hence has form~\eqref{eq:forced}.
Completeness ensures that $b_jc_i$ is present, so it belongs to $S_j$.
If $S_j$ had two chords, its form $acbde$ would require the chord at $c_i$, already used by $P_i$.
Every remaining cycle at $d_j$ contains a path $ed_jc$ and also $b_j$, since $j_1=0$.
As $b_j$ is not adjacent to $e$, the cycle continues from $c$ to $b_j$.
It closes through $A$ because $b_j$ has no turn and its chord is already used.
\end{proof}

\subsection{Restrictions on the class sizes}\label{sub:sizes}

For two consecutive classes let $s_{XY}=x_X+x_Y$.
We use the order $AB,BC,CD,DE,EA$ for the coordinates of the vector $s$ of these five sums.
Then $\sum_i s_i=2r$, and we can recover the class sizes from
\begin{equation}\label{eq:recover}
 x_i=r-s_{i+1}-s_{i+3},
\end{equation}
since the two subtracted sums contain all four other entries of $(x_1,\ldots,x_5)$.
Moreover, $A_i$ is odd precisely when $s_{i-1}$ and $s_i$ have different parity.

Let $g=(0,1,0,-1,-1)$ and $\mathbf1=(1,1,1,1,1)$.
The following bounds hold coordinatewise.
\begin{equation}\label{eq:sizes}
 s\ge g\quad(r\le2),\qquad s\ge g+\mathbf1\quad(r\ge3).
\end{equation}
Indeed, in the reduced packing $p\ge q^2+\gamma_r q-o(q)$.
By~\eqref{eq:counts} we have $e_{BC}\ge p$, $e_{AB},e_{CD}\ge p-q-O(1)$, and $e_{DE},e_{EA}\ge p-2q-O(1)$.
On the other hand, $e_{XY}\le q^2+s_{XY}q+O(1)$.
Since $s_{XY}$ is an integer, the bounds follow by rounding up $\gamma_r$, $\gamma_r-1$, or $\gamma_r-2$, respectively.

For a consecutive pair $j$ let $\mathbf e_j$ denote its unit vector in the above order.
We will need the following refinement of~\eqref{eq:sizes}.

\begin{lemma}\label{lem:oddsize}
Up to reflection, there is a pair $k\in\{BC,CD,DE\}$ with the following properties.
If $r=3$, then $s=g+\mathbf1+2\mathbf e_k$.
If $r=1$, then $s=g+2\mathbf e_k+\mathbf e_j$ for a consecutive pair $j$.
In the latter case both matchings in the reduced packing have size $q+o(q)$, $y=3q/5+o(q)$, and $q+o(q)$ ordinary edges are missing in $j$, with only $o(q)$ missing elsewhere.
\end{lemma}

\begin{proof}
Suppose $r\in\{1,3\}$ and consider the reduced packing.
Let $W=A\cup B\cup C\cup D$, and let $2\delta$ be the number of classes in $\mathcal O\triangle W$.
Each odd class in $W$ contributes $q/2+O(1)$ to $|\mathcal O|/2$.
If $E$ is odd, its net contribution to $|\mathcal O|/2-U$ is $-q/2+O(1)$ since every vertex of $E$ is unmatched.
As $5\gamma_r-2r=1$, \eqref{eq:total} and~\eqref{eq:odd} imply
\[
 q-o(q)\le m-\ell=(2-\delta)q
 -\sum_{X\subseteq\mathcal O\cap W}U_X
 -\sum_v\left\lfloor\frac{\mu(v)}2\right\rfloor+O(1),
\]
where $X$ ranges over classes.
Thus $\delta=0$ or $1$.
If $\delta=1$, both sums are $o(q)$ and $y=\gamma_r q+o(q)$.
In particular, vertices of missing degree at least two account for only $o(q)$ missing incidences, since $d\le3\lfloor d/2\rfloor$ for $d\ge2$.

Suppose for now that $\delta=1$.
Every odd class in $W$ has only $o(q)$ unmatched vertices.
If both classes of one matching, say $B,D$, were even, then $A,C$ would be odd and $E$ even.
By~\eqref{eq:parity}, all but $o(q)$ vertices of $A,C,E$ would have even missing degree.
These three classes would therefore account for only $o(q)$ missing incidences.
Since $B,D$ are nonconsecutive, every missing edge meets one of $A,C,E$, so $\ell=o(q)$.
Each matched vertex in $B$ misses at least one edge, whence $m_D=o(q)$, while $m_A=q+o(q)$.
It follows from~\eqref{eq:counts} that
\[
 q^2+s_{DE}q+o(q)=e_{DE}=p-m+2o_D=q^2+(\gamma_r-1)q+o(q).
\]
This is impossible because $s_{DE}$ is an integer and $\gamma_r-1$ is not.

Thus each matching meets an odd class, and both have size $q+o(q)$.
By~\eqref{eq:parity}, in each of the two classes of $\mathcal O\triangle W$ all but $o(q)$ vertices have missing degree one.
In the other classes all but $o(q)$ vertices have missing degree zero.
Since the vertices of higher missing degree account for $o(q)$ incidences, all but $o(q)$ missing edges join the two classes of $\mathcal O\triangle W$.
They must form a consecutive pair $j$, and $q+o(q)$ edges are missing there.

Let $s'=s-\mathbf e_j$ if $\delta=1$, and $s'=s$ if $\delta=0$.
For $\delta=1$ we have $e_{XY}=q^2+s'_{XY}q+o(q)$ for every consecutive pair.
Thus the proof of~\eqref{eq:sizes} yields the same lower bounds for $s'$ in either case.
Let $a=(r-1)/2$.
The parity changes of $s'$ occur precisely at the four classes of $W$, since subtracting $\mathbf e_j$ reverses the parity changes at the two classes of $j$.
The vector $g+a\mathbf1$ has the same parity changes.
Hence the five nonnegative coordinates of $s'-g-a\mathbf1$ have the same parity.
Their sum is $2r-\delta+1-5a=3-a-\delta\le3$, so they cannot all be odd.
The sum must be even, forcing $a+\delta=1$.
Thus the sum is two and exactly one coordinate equals two.
Reflection interchanges $AB$ with $CD$ and $EA$ with $DE$, as required.
\end{proof}

\subsection{The cases \texorpdfstring{$r=2,4$}{r = 2, 4}}\label{sub:upper24}

\noindent\textbf{Proof of the upper bound of Theorem \ref{thm:main} when $r=2,4$}.
Suppose that the original packing has $q^2+rq/2+f$ cycles, where $f\ge 1$.
By \eqref{eq:total} and \eqref{eq:odd},
\[
 \frac{rq}{2}+5f-\rho=m-\ell\le \frac{|\mathcal O|}{2}.
\]
Since $\rho=O(1)$ and each class has size $q+O(1)$, at least $r$ classes are odd.
If exactly $r$ classes are odd, then
\begin{equation}\label{eq:exactodd}
 10\le 10f\le 2\rho+\sum_{X\subseteq\mathcal O}x_X,
\end{equation}
where the sum is over the odd classes.

Every cycle without a chord uses one edge between each pair of consecutive classes.
There are at most $m$ cycles with a chord, so for consecutive classes $X,Y$ we have
\[
 (q+x_X)(q+x_Y)\ge q^2+rq/2+f-m\ge q^2+(r/2-2)q-O(1).
\]
Thus $x_X+x_Y\ge r/2-2$ by integrality.
Let $-h$ be the minimum of the five integers $x_X=|X|-q$.
We have $h\ge 0$ since their sum is $r<5$.
To estimate $\rho$, observe that
\begin{equation}\label{eq:rhoestimate}
\begin{aligned}
 \rho&=(x_A+x_C)(x_B+x_D)+x_E^2-(x_A-x_E)(x_D-x_E)\\
 &\le (r-x_E)^2/4+x_E^2-(x_A-x_E)(x_D-x_E).
\end{aligned}
\end{equation}
The equality follows by expansion.
The two factors in the first product sum to $r-x_E$, so their product is at most $(r-x_E)^2/4$.
We may rotate the classes in \eqref{eq:rhoestimate}.
In particular, if $x_X=-h$, then $x_Y\ge h+r/2-2$ for each of the two classes $Y$ consecutive to $X$.

%\pagebreak[19]
\medskip
\noindent \textbf{Case 1.} $r=4$.

There are four odd classes.
For this case only, label the classes in cyclic order so that $E$ is the even class.
The sum of the degrees in the complete blowup is even, so $|\mathcal O|=4q+4-x_E$ is even.
Thus $x_E$ is even.
Since $A$ and $D$ are odd, $x_B$ and $x_C$ are odd, and since $B$ and $C$ are odd, $x_A$ and $x_D$ are even.

Suppose first that $h\ge 1$.
With a smallest class in the last position, each factor in the product subtracted in \eqref{eq:rhoestimate} is at least $2h$.
By \eqref{eq:exactodd} and $x_E\ge-h$,
\[
 5\le \rho+\frac{4-x_E}{2}
 \le \frac{(4+h)^2}{4}+h^2-4h^2+\frac{4+h}{2}
 =6+\frac{5h}{2}-\frac{11h^2}{4}.
\]
This is impossible for $h\ge 2$.
If $h=1$, the minimum occurs at $B$ or $C$.
For each of the two neighboring classes $Y$ we have $x_Y\ge1$, and for one of them $x_Y$ is even and hence at least two.
The subtracted product is therefore at least six in place of four.
This lowers the last bound to $15/4<5$.

We now have $x_X\ge0$ for every class $X$.
If $x_E>0$, parity and $\sum_X x_X=4$ force the five values to be $(0,1,1,0,2)$ in cyclic order from $A$.
Then $\rho+(4-x_E)/2=2$, contradicting~\eqref{eq:exactodd}.
Hence $x_E=0$.
The two positive odd integers $x_A+x_C$ and $x_B+x_D$ sum to four, so \eqref{eq:rhoestimate} yields $\rho\le 3$.
It follows that
\[
 2q+2\le 2q+5f-\rho=m-\ell\le |\mathcal O|/2=2q+2.
\]
Equality in \eqref{eq:odd} implies that every vertex in $\mathcal O$ is matched and $\mu(v)\le 1$ for every vertex $v$.
By \eqref{eq:parity}, the vertices in $\mathcal O$ have even missing degree and hence miss no ordinary edge.
A missing ordinary edge would then have both ends in $E$, which is impossible.
By \eqref{eq:parity} again, no vertex in $E$ is matched.
Consequently every vertex in $C$ is matched to a vertex in $A$, and every vertex in $B$ is matched to a vertex in $D$.
Thus $x_A\ge x_C\ge1$ and $x_D\ge x_B\ge1$.
As $x_A$ and $x_D$ are even, $x_A+x_B+x_C+x_D\ge6$, a contradiction.

\medskip
\noindent \textbf{Case 2.} $r=2$.

We return to the labeling in which the two types in Lemma~\ref{lem:matching} are $AC$ and $BD$.
For $h=0$ we have $\rho\le 1$ by \eqref{eq:rhoestimate} at a class of minimum size.
For $h\ge1$, each class $Y$ consecutive to a smallest class satisfies $x_Y\ge h-1$, so
\begin{equation}\label{eq:rhotwo}
 \rho\le (2+h)^2/4+h^2-(2h-1)^2=h(20-11h)/4.
\end{equation}
The right side is $9/4$ for $h=1$ and negative for $h\ge2$, so $\rho\le 2$ by integrality.
If only two classes were odd, we would have $\sum_{X\subseteq\mathcal O}x_X\le 2+3h$ since $x_X\ge-h$ for each of the three even classes.
For $h=0$ this contradicts \eqref{eq:exactodd}, and for $h\ge1$ we obtain
\[
 10\le 2\rho+2+3h\le 2+13h-11h^2/2\le 2+169/22<10.
\]
Since the number of odd classes is even, four classes are odd.
Adding $m-\ell\ge q-O(1)$ and $m+\ell\ge |\mathcal O|/2=2q+O(1)$ yields $m\ge 3q/2-O(1)$.
By Lemma~\ref{lem:matching}, only $O(1)$ cycles are deleted.

\begin{claim}
The class sizes in the order $A,B,C,D,E$ are $q,q+1,q+1,q,q$.
\end{claim}
\begin{proof}
Suppose first that $E$ is odd.
Only $O(1)$ chords of the original packing meet $E$, so at least $q-O(1)$ vertices in $E$ are unmatched and each misses an ordinary edge.
Thus $\ell\ge q-O(1)$.
Since $m-\ell\ge q-O(1)$ and $m\le 2q+O(1)$, we have $m=2q+O(1)$ and $\ell=q+O(1)$.
Both matchings in the reduced packing therefore have size $q+O(1)$.
In the unique even class at least $q-O(1)$ vertices are matched, and each of them also misses an ordinary edge.
These two groups of vertices account for all but $O(1)$ of the $2\ell$ missing incidences.
Hence every missing degree is bounded and all but $O(1)$ missing edges join the even class to $E$.
Both conclusions persist after the deletion of $O(1)$ cycles.
The even class is consecutive to $E$, so by reflection we may assume that it is $A$.

Let $j$ and $k$ be the numbers of chords of types $BE$ and $CE$, respectively, in the original packing.
For each deleted $BE$ chord, all but $O(1)$ vertices of $A$ remain common neighbors of its ends.
By Lemma~\ref{lem:deleted}, the resulting transversals visit all but $O(1)$ vertices of $D$.
Since $j=O(1)$, all but $O(1)$ vertices of $D$ are visited for every such chord.
Only $O(1)$ vertices of $D$ are unmatched, and $L_{BC}=O(1)$.
Hence among the vertices visited for every such chord we can choose a matched $d\in D$ whose mate $b$ misses no edge to $C$.
The $j$ transversals through $d$ are distinct since they use distinct unmatched vertices of $B$.
Each omits $b$ and uses exactly one edge from $d$ to $C$.
By \eqref{eq:mate}, $j\le \mu_C(b)+1=1$.
The same argument at a matched vertex of $A$ whose mate misses no edge to $B$ yields $k\le1$.

In the original packing, $U\ge q+x_E-j-k$ and $|\mathcal O|=4q+2-x_A$.
Substitution in \eqref{eq:odd} yields
\[
 5f\le \rho+1-x_A/2-x_E+j+k\le \rho+3-x_A/2-x_E.
\]
The parity argument in Case 1, now with $A$ as the even class, shows that $x_A,x_B,x_E$ are even and $x_C,x_D$ are odd.
Only $x_Cx_D$ is odd in the sum defining $\rho$, so $\rho$ is odd.
Also $x_A+x_E$ is even and at least $-1$, so $x_A+x_E\ge0$.
Thus $-x_A/2-x_E\le -x_E/2\le h/2$, and $5f\le \rho+3+h/2$.
For $h\le1$ the right side is at most $9/2$ since $\rho$ is odd and at most two.
For $h\ge2$, \eqref{eq:rhotwo} bounds it by $3+11h(2-h)/4\le3$.
Both contradict $f\ge1$.

We conclude that $E$ is even.
Now $x_A,x_D,x_E$ are even and $x_B,x_C$ are odd.
Thus in the order $AB,BC,CD,DE,EA$ the parities of $s$ are $(1,0,1,0,0)$.
By \eqref{eq:sizes}, the five entries of $s-g$ are nonnegative odd integers.
Their sum is five, so $s=(1,2,1,0,0)$.
For instance, $x_A=2-s_{BC}-s_{DE}=0$, and the successive differences $s_{AB}-x_A$, $s_{BC}-x_B$, $s_{CD}-x_C$, and $s_{DE}-x_D$ yield $1,1,0,0$ as required.
\end{proof}

For the rest of this case all counts refer to the reduced packing unless otherwise specified.
In particular, $p=q^2+y$ with $y\ge q-O(1)$.
Outside $E$ every matched vertex has even missing degree, and every unmatched vertex has odd missing degree.
Let $S$ be the set of unmatched vertices outside $E$, and for a chord $K$ let $\mu(K)$ be the sum of the missing degrees of its endpoints.

For each outward chord we choose a chord whose endpoints form an incomplete pair.
If the endpoints of the outward chord form an incomplete pair, we choose the chord itself.
Otherwise Lemma~\ref{lem:complete} and its reflection yield a unique turn at its outer endpoint.
We choose the inward chord in the cycle of this turn, as in \eqref{eq:forced}.
The endpoints of this inward chord form an incomplete pair by Lemma~\ref{lem:complete}.
Its cycle determines the turn and hence the original outward chord.
Thus all the chosen chords are distinct, since an inward chord is never outward.
Let $\mathcal F$ consist of the chosen chords.
Then $|\mathcal F|=\omega$ and $\mu(K)/2$ is a positive integer for every $K\in\mathcal F$.

Here $\rho=1$, so \eqref{eq:total} and \eqref{eq:counts} yield
\[
 \ell=m+4q+1-5y\quad \text{and}\quad  L_E=2m-2y-2\omega.
\]
The sum of the missing degrees outside $E$ is $2\ell-L_E$.
Grouping these degrees by unmatched vertices and matched pairs, dividing by two, and subtracting $\omega$, we obtain
\begin{equation}\label{eq:twodeficit}
 4(q-y)+1=\frac12\sum_{z\in S}\mu(z)
 +\sum_{K\in\mathcal M\setminus\mathcal F}\frac{\mu(K)}2
 +\sum_{K\in\mathcal F}\left(\frac{\mu(K)}2-1\right).
\end{equation}
Each inner class has at least one unmatched vertex since it is larger than the corresponding outer class.
Thus the first term is at least one, and the other two are nonnegative.
This proves $y\le q$ for the reduced packing.
Since $y\ge q-O(1)$, all three terms in \eqref{eq:twodeficit} are bounded.
In particular, $|S|=O(1)$, $m=2q+O(1)$, and $\ell=q+O(1)$.

\begin{claim}
The sum $D_0$ of the missing degrees in $A\cup D$ and the number $t$ of cycles of type $\mathrm{II}$ in either orientation are both bounded.
\end{claim}
\begin{proof}
The two middle turns in a cycle of type $\mathrm{II}$ have adjacent centers.
At most $|S|^2$ such cycles have both centers unmatched, since the edge between the centers determines the cycle.
Suppose just one center $w$ is unmatched, and let $z$ be the other center and $x$ its mate.
The cycle omits $x$, so $xw$ is missing or has the color of $xz$.
In the first case, the missing incidence at $w$ is counted in the first term of \eqref{eq:twodeficit}.
In the second case, $xz\notin\mathcal F$.
Indeed, the outer leg of an outward chord goes to $E$, and the outer leg of an inward chord in $\mathcal F$ goes to a matched vertex by \eqref{eq:forced}.
Moreover, the turn at $z$ omits $x$, so \eqref{eq:mate} and parity imply $\mu(x)\ge2$.
Hence $xz$ contributes at least one to the second term of \eqref{eq:twodeficit}.
In either case the missing edge $xw$ or the chord $xz$ with its leg $xw$ determines $zw$.
Thus only $O(1)$ cycles have an unmatched center.

There are consequently at least $2t-O(1)$ middle turns at matched inner vertices.
Each omits the mate of its center.
Summing \eqref{eq:mate} over those vertices yields $4t-O(1)\le D_0$.
On the other hand, every missing edge outside $BC$ has exactly one outer endpoint.
Thus $D_0=\ell-L_{BC}$ and by \eqref{eq:counts},
\[
 2t=(q+1)^2-p-L_{BC}=D_0+O(1).
\]
Together the two estimates imply $t,D_0=O(1)$.
\end{proof}

Since $L_E\le D_0$, the formula for $L_E$ yields $\omega=q+O(1)$.
We show that no chord was deleted.
Suppose first that a chord of type $AD$ was deleted.
Its endpoints miss only $O(1)$ edges to $E$, so Lemma~\ref{lem:deleted} yields $q-O(1)$ transversals through these endpoints with distinct vertices in each of $B$ and $C$.
If a visited vertex $c\in C$ has an outward chord $ac$, its transversal omits $a$ since the vertex of $A$ on the transversal is unmatched.
Let $b$ be the vertex of $B$ on this transversal.
If $ab$ were present, the triangle $abc$ would force $ab$ to have the color of $ac$, since the transversal containing $bc$ omits $a$.
This is impossible since the leg at $a$ goes to $E$.
Distinct such $c$ have distinct mates $a$, so $o_A\le L_{AB}+O(1)$.
By reflection $o_D\le L_{CD}+O(1)$.
Hence $\omega\le D_0+O(1)$, a contradiction.

Suppose next that a chord $b_0e_0$ of type $BE$ was deleted.
The missing degree of $b_0$ is bounded by \eqref{eq:twodeficit}, and that of $e_0$ is at most $L_E$.
By Lemma~\ref{lem:deleted}, there are $q-O(1)$ transversals $ab_0cde_0$, with distinct vertices in each of $A,C,D$.
For all but $O(1)$ of these transversals, $a$ and $c$ are mates.
Indeed, the transversals visit all but $O(1)$ vertices of each of $A$ and $C$, and there are only $O(1)$ unmatched vertices in these classes.
Thus all but $O(1)$ chords in $AC$ have both endpoints visited, and for each such chord the two edges to $b_0$ are in transversals.
Neither has the color of the chord, so the triangle forces them to be in the same transversal.

The sum of the missing degrees in $B\cup D$ is $\ell-L_{AE}=q+O(1)$, and each incomplete pair in $BD$ accounts for at least two of these incidences.
Since only $O(1)$ vertices of $D$ are unmatched, at least $q/2-O(1)$ of the transversals have $a$ and $c$ as mates and $d$ in a complete pair $bd$.
We may also require $ab$ to be present, since $L_{AB}=O(1)$ and the vertices $a$ are distinct.
Since the transversal $ab_0cde_0$ through $d$ omits $b$, Lemma~\ref{lem:complete} implies that $bd$ is not outward.
The edge $bc$ is present by completeness.
In the triangle $bcd$, the edge $cd$ belongs to the transversal, which omits $b$, so $bc$ has the color of $bd$.
This color already uses two edges at $b$, namely $bc$ and $bd$.
The triangle $abc$ therefore forces $ab$ to have the color of $ac$.

By Lemma~\ref{lem:complete}, no cycle turns at $b$.
Since $bd$ already belongs to another cycle, the cycle of $ac$ contains a path $cabc'$ with $c'\in C$.
Its last vertex must lie in $B$ or $D$, since $c$ has no neighbor outside $B\cup D$ other than $a$.
A vertex in $B$ produces a cycle of type $\mathrm{II}$.
A vertex in $D$ makes $ac$ an inward chord, which cannot belong to $\mathcal F$ since its leg $ab$ would identify $bd$ as the complete outward chord from which it was chosen.
There are only $O(1)$ cycles of the first kind by the claim and only $O(1)$ of the second kind by \eqref{eq:twodeficit}, since every inward chord is incomplete.
This is impossible because the distinct vertices $c$ determine distinct chords $ac$, each in a cycle with only one chord.
Reflection excludes deleted chords of type $CE$ as well.
Thus the reduced packing is the original packing, and $y\le q$ contradicts $f\ge1$.
$\hfill\qed$

\subsection{The cases \texorpdfstring{$r=0,1$}{r = 0, 1}}\label{sub:upper01}

\noindent\textbf{Proof of the upper bound of Theorem \ref{thm:main} when $r=0,1$}.
We first determine the class sizes.
We then prove both inequalities in~\eqref{eq:integer} for the reduced packing and show that no cycle was deleted.

\begin{claim}\label{cl:sizes01}
Up to reflection, the class sizes are as follows.
\[
\begin{array}{c@{\quad}ccccc}
\toprule
 r&|A|&|B|&|C|&|D|&|E|\\
\midrule
 0&q-1&q+1&q+1&q-1&q\\
 1&q&q&q+2&q&q-1\\
\bottomrule
\end{array}
\]
In both cases only $O(1)$ cycles were deleted.
\end{claim}
\begin{proof}
First let $r=1$.
By Lemma~\ref{lem:oddsize}, $s'=s-\mathbf e_j=g+2\mathbf e_k$, where $k$ is $BC$, $CD$, or $DE$.
We have $e_{XY}=q^2+s'_{XY}q+o(q)$ for each consecutive pair.
Moreover, in each class of $j$, all but $o(q)$ vertices miss exactly one edge in $j$ and no other edge, as shown in the proof of the lemma.
In each other class all but $o(q)$ vertices miss no edge.
Thus at all but $o(q)$ vertices of $X$ the used degree toward $I$ minus that toward $J$ is $s'_{XI}-s'_{XJ}$.

If $k=DE$, then $s'_{DE}=1$, and~\eqref{eq:counts} yields $2o_D=e_{DE}-p+m=(1-3/5+2)q+o(q)>2m_D$, a contradiction.
If $k=BC$, the two inner degree differences are three at all but $o(q)$ vertices.
Since each leg contributes at most one, \eqref{eq:degree} forces a middle turn at all but $o(q)$ matched inner vertices.
Each such turn omits the mate of its center.
By~\eqref{eq:mate}, that mate must miss an edge to the middle class.
Hence both $L_{AB}$ and $L_{CD}$ are at least $q-o(q)$, whereas only one consecutive pair has more than $o(q)$ missing edges.

We must therefore have $k=CD$.
Now $s'_{CD}-s'_{DE}=3$ and $2o_D=(-1-3/5+2)q+o(q)=2q/5+o(q)$.
At a matched vertex of $D$ with used degree difference three, \eqref{eq:degree} requires one turn if the leg goes to $C$ and two if it goes to $E$.
Thus there are at least $q+o_D-o(q)$ turns at matched vertices of $D$.
If $j\ne BC$, summing $h\le\mu_C(b)$ in~\eqref{eq:mate} over the pairs $bd$ shows that only $o(q)$ of these turns can omit the mate.
All others require distinct $AC$ chords by~\eqref{eq:forced}, more than the $q+O(1)$ available.
Hence $j=BC$ and $s=(0,2,2,-1,-1)$.
Equation~\eqref{eq:recover} yields the stated sizes for $r=1$.

Now let $r=0$.
By~\eqref{eq:sizes}, $s-g$ has nonnegative integer coordinates summing to one.
Up to reflection the extra unit occurs at $BC$, $DE$, or $CD$.
The choice $BC$ yields the stated sizes by~\eqref{eq:recover}.
For the other two choices, the vectors $(x_A,x_B,x_C,x_D,x_E)$ are
\[
 (-1,1,0,0,0)\quad\text{for }DE,\qquad
 (0,0,1,0,-1)\quad\text{for }CD.
\]
Let $\delta=1$ in the first alternative and $\delta=0$ in the second.
Then $(\Delta_A,\Delta_B,\Delta_C,\Delta_D)=(1,1,\delta,2-2\delta)$.
At matched vertices the missing degrees in $A,B$ are even and those in $D$ are odd.

Consider the following collection $\mathcal P$ of chords.
Include $ac$ if $\mu(a)>0$ or $\mu_B(c)>0$.
Include $bd$ if $\mu(b)>0$, if $\mu(d)>1$, or if $\delta=1$ and $\mu_C(d)>0$.
We show that $\omega\le|\mathcal P|$ by assigning a distinct member of $\mathcal P$ to each outward chord.
An outward chord in $\mathcal P$ represents itself.
For an outward $ac$ outside $\mathcal P$, we have $\mu(a)=\mu_B(c)=0$.
Since the leg at $a$ goes to $E$, \eqref{eq:degree} forces one turn at $a$.
For an outward $bd$ outside $\mathcal P$, we have $\mu(b)=0$ and $\mu(d)=1$.
If $\delta=1$, the missing edge at $d$ goes to $E$, so $2T_C(d)=0+1+1=2$.
If $\delta=0$, then $2T_C(d)\ge2+1-1=2$.
In each case the turn contains the mate by~\eqref{eq:mate}.
Choose one such turn and assign to the outward chord the inward chord of~\eqref{eq:forced} or its reflection.
These inward chords are distinct because each determines its turn, and none represents an outward chord already in $\mathcal P$.

To see that each assigned inward chord belongs to $\mathcal P$, first consider an inward $ac$ with $\mu(a)=0$.
By~\eqref{eq:inner}, $\mu_B(c)\ge\delta+1+\mu_D(c)>0$.
For an inward $bd$ with $\mu(d)=1$, the reflection of~\eqref{eq:strong} implies $2T_C(b)\le\mu_C(d)\le1$.
If $\mu(b)=0$, then~\eqref{eq:degree} and the inward leg would imply $2(T_C(b)-T_A(b))=2$.
This contradiction shows that $\mu(b)>0$.
The assignment is therefore injective into $\mathcal P$.

We bound $2|\mathcal P|$ by counting missing incidences.
Positive missing degrees at matched vertices of $A,B$ are at least two.
Every unmatched vertex of $B$ and every matched vertex of $D$ has odd missing degree.
After reserving one incidence at each of these vertices, a matched $d$ with $\mu(d)>1$ still has at least two incidences.
Counting the two conditions for $ac$ and the three for $bd$ in order yields
\[
\begin{aligned}
 2\omega\le 2|\mathcal P|
 &\le (L_{AB}+L_{AE})+2L_{BC}+(L_{AB}+L_{BC}-U_B)+(L_{CD}+L_{DE}-m_D)+2\delta L_{CD}\\
 &=3\ell-L_{AB}-2(1-\delta)L_{CD}-2L_E-q-\delta,
\end{aligned}
\]
where $U_B+m_D=|B|=q+\delta$.
Here $\rho=-\delta$ and $(|A|+|D|)|E|=2q^2-(2-\delta)q$.
By~\eqref{eq:total} and~\eqref{eq:counts},
\[
 \ell=m-\delta-5y\quad \text{and}\quad 
 2\omega=2m-(2-\delta)q-2y-L_E.
\]
Substituting and dropping the nonpositive term $-L_{AB}$ yields
\[
 13y\le m+(1-\delta)q-4\delta-2(1-\delta)L_{CD}-L_E.
\]
If $\delta=1$, then $E$ is odd and unmatched, so $L_E\ge q$.
Since $m\le2q-1$, we obtain $13y\le q-5$.
If $\delta=0$, matched vertices in $D$ and in $C$ each miss at least one edge.
Thus $L_{CD}+L_E\ge m_D$ and $L_E\le\ell-m_A=m_D-5y$, since no missing ordinary edge joins $C$ to $E$.
It follows that $2L_{CD}+L_E\ge 2m_D-L_E\ge m_D+5y$, whence $18y\le q+m_A\le2q$.
Both bounds contradict $y\ge q/7-o(q)$.

Finally, every cycle of the original packing either uses an $AE$ edge or contains a chord.
In both rows $|A||E|=q(q-1)$, so the original number of chords is at least $q+y_r$.
This exceeds $(1+\varepsilon)q$ for some fixed $\varepsilon>0$ and all large $q$.
Lemma~\ref{lem:matching} proves the assertion on deletions.
\end{proof}

We continue with the reduced packing.
Let $u=U_A$, $v=U_D$, and $s_0=u+v$.
By Claim~\ref{cl:sizes01} both outer classes are odd and both inner classes are even.
Thus a matched outer vertex has even missing degree, whereas an unmatched outer vertex and a matched inner vertex have odd missing degree.
Let $I_m$ count the middle turns at matched inner vertices.

\begin{claim}\label{cl:product}
We have $2y\le(u+1)(v+1)+1$ if $r=0$, and $2y-q\le(u+1)(v-1)+1$ if $r=1$.
\end{claim}
\begin{proof}
Every cycle visits two outer vertices except a cycle of type $\mathrm{II}$, which visits one.
Thus the sum of the used degrees at outer vertices is $4p-2t$.
For an outer vertex $z$ let $g_z$ be its degree in the complete blowup.
The same degree sum equals $\sum_{z\in A\cup D}(g_z+1)-s_0-L_s-L_E$, since each matched vertex has one chord.
The sum of $g_z+1$ is $2(q-1)(2q+2)$ for $r=0$ and $q(2q)+q(2q+2)$ for $r=1$.
Consequently,
\begin{equation}\label{eq:visits}
 2t=4y-2rq+4(1-r)+s_0+L_s+L_E.
\end{equation}
Each middle turn at a matched inner vertex omits its mate.
The missing degrees of those mates are even, and at least $s_0$ missing incidences occur at unmatched outer vertices.
Summing~\eqref{eq:mate} therefore yields
\begin{equation}\label{eq:Im}
 2I_m\le L_s+L_E-s_0.
\end{equation}
Each cycle of type $\mathrm{II}$ has two adjacent middle turn centers, one in $B$ and one in $C$.
At most $U_BU_C$ such cycles have both centers unmatched, since the joining edge determines the cycle.
Every other such cycle contributes to $I_m$.
Hence $2t\le2U_BU_C+L_s+L_E-s_0$.
Comparing with~\eqref{eq:visits} yields $2y-rq\le U_BU_C-s_0-2(1-r)$.
Since $U_C=|C|-|A|+u$ and $U_B=|B|-|D|+v$, the product is $(u+2)(v+2)$ for $r=0$ and $(u+2)v$ for $r=1$.
Substitution proves both inequalities.
\end{proof}

For $r=1$, each of the $q-v$ matched vertices $b\in B$ has $\Delta_B=2$.
Its mate $d$ has even missing degree, so~\eqref{eq:inner} yields $\mu(b)+\mu(d)\ge1+2\mu_A(b)$.
Include also the missing incidences at the $s_0$ unmatched outer vertices.
The only edges counted twice are between a matched $b$ and an unmatched vertex in $A$, and their number is at most $\sum_{b\in B,\,b\ \mathrm{matched}}\mu_A(b)$.
The extra terms $2\mu_A(b)$ therefore cover every repetition.
It follows that $\ell\ge q-v+s_0=q+u$.
Since $m=2q-s_0$ and $\rho=0$, \eqref{eq:total} yields $\ell=4q-s_0-5y$ and hence
\begin{equation}\label{eq:linearone}
 2u+v\le3q-5y.
\end{equation}

\Needspace{5\baselineskip}
\begin{claim}\label{cl:linearzero}
If $r=0$, then $14y+\max\{s_0,L_E\}\le2q$.
\end{claim}

\begin{proof}
For this proof only, label each vertex outside $E$ by $\mathsf{o}$ if its chord is outward, by $\mathsf{n}$ if its chord is not outward, and by $\mathsf{u}$ if it is unmatched.
Let $P$ count outer turns whose centers have label $\mathsf{n}$ or $\mathsf{u}$.
At unmatched inner vertices let $I_0$ and $J_0$ count the middle and far turns, respectively.
Let $H$ be the number of missing edges of the following two kinds combined.
\begin{enumerate}
\item A missing edge in $AB$ or $CD$ has a matched outer endpoint and an inner endpoint labeled $\mathsf{n}$.
\item A missing edge in $BC$ has one endpoint labeled $\mathsf{o}$ and the other labeled $\mathsf{u}$.
\end{enumerate}
We first prove that
\begin{equation}\label{eq:arrows}
 2J_0+t\le2P+I_0+H+\omega.
\end{equation}

No cycle meeting $E$ contributes to $J_0$ or $t$.
By~\eqref{eq:patterns}, up to reflection each cycle avoiding $E$ has the form $abxzc$, with chord $ca$ and with $a,b,c$ in $A,B,C$, respectively.
Both endpoints of $ca$ have label $\mathsf{n}$.
Let $N_0$ count these cycles in which $b$ has label $\mathsf{n}$, including the reflected cycles.
Equivalently, $N_0$ counts the outer legs joining two vertices labeled $\mathsf{n}$.
We will bound $2J_0+t+N_0$ and then cancel $N_0$.

A cycle with an outer turn counted by $P$ contributes at most two to $2J_0+t+N_0$.
Indeed, it cannot have type $\mathrm{II}$, and a far turn counted by $J_0$ requires $b$ to be unmatched, which excludes a contribution to $N_0$.
These cycles contribute at most $2P$ altogether.

On the remaining cycles avoiding $E$, every outer turn is centered at a vertex labeled $\mathsf{o}$.
Select the following directed edges.
The condition in the last column concerns only the edge in that column.
\[
\begin{array}{c@{\quad}c@{\qquad}c@{\qquad}l}
\toprule
\text{type}&(x,z)\in&\text{always select}&\text{also select}\\
\midrule
\mathrm{I}&A\times B&z\to c&x\to b\ \text{if }b\text{ has label }\mathsf{u}\\
\mathrm{II}&C\times B&z\to c&x\to b\ \text{if }b\text{ has label }\mathsf{n}\\
\mathrm{III}&C\times D&\text{none}&x\to b\ \text{if }b\text{ has label }\mathsf{n}\\
\bottomrule
\end{array}
\]
For type $\mathrm{I}$, the two edges account for the two units at an unmatched $b$, while the first alone suffices if $b$ has label $\mathsf{n}$.
For type $\mathrm{II}$, the first accounts for the cycle in $t$ and the second for its possible contribution to $N_0$.
For type $\mathrm{III}$, only the contribution to $N_0$ is possible.
Thus there are at least as many selected edges as units still to be counted.

If a selected edge of a type $\mathrm{II}$ cycle starts at an unmatched vertex, count the middle turn there in $I_0$ and discard this directed edge.
In type $\mathrm{I}$, replace $z\to c$ by $x\to z$ if $z$ is unmatched.
In type $\mathrm{III}$, replace $x\to b$ by $z\to x$ if $x$ is unmatched.
Within each cycle the turns counted are distinct, as are the remaining directed edges, and different cycles have disjoint edge sets.

Consider a remaining directed edge $v\to w$ and let $v'$ be the mate of $v$.
There are two possibilities.
\begin{enumerate}
\item The vertex $v$ is a matched inner vertex and $w$ is an inner vertex labeled $\mathsf{n}$.
If $v=z\in B$, the cycle contains no vertex of $D$.
If $v=x\in C$, the only vertex in $A$ is $a$, whose mate is $c$.
Thus the cycle omits $v'$.
By the triangle on $vv'$, the edge $v'w$ is missing or has the color of $vv'$.
In the former case it contributes to $H$.
In the latter case it is an outer leg ending at $w$, so it contributes to $N_0$.
\item The vertex $v$ is an outer vertex labeled $\mathsf{o}$ and $w$ is an unmatched inner vertex.
In type $\mathrm{I}$ the only possible mate on the cycle would be $c$, which has label $\mathsf{n}$.
In type $\mathrm{III}$ it would be $b$, which has label $\mathsf{n}$ by the selection rule.
Again $v'$ is absent.
Thus $v'w$ is a missing $BC$ edge counted by $H$ or the inner leg of an outward chord.
There are at most $\omega$ such legs.
\end{enumerate}
In the first case the outer endpoint of $v'w$ identifies $v'$, and in the second case its endpoint labeled $\mathsf{o}$ identifies $v'$.
The two cases use different class pairs.
Consequently $v'w$ always recovers $v\to w$, so no image is counted twice.
We have proved $2J_0+t+N_0\le2P+I_0+H+N_0+\omega$, which implies~\eqref{eq:arrows}.

Let $R_0$ count the missing edges in $AB\cup CD$ with an unmatched outer endpoint.
At the unmatched inner vertices let $D_0$ be the total number of missing incidences toward the middle class minus the total toward the far class.
For the outer vertices counted in $P$ the difference $\Delta_X$ is one, and the leg at each vertex labeled $\mathsf{n}$ cancels this one.
The $U_B+U_C=s_0+4$ unmatched inner vertices all have $\Delta_X=2$.
Summing~\eqref{eq:degree} therefore yields
\[
 2P\le s_0+L_E-R_0\quad \text{and}\quad 
 2J_0=2I_0-2(s_0+4)+D_0.
\]
Also $H-D_0\le L_s$.
Indeed, every missing $BC$ edge counted by $H$ is canceled by a missing middle incidence at its unmatched end.
In $AB\cup CD$ the positive contributions from $H$ and $-D_0$ have inner endpoints labeled $\mathsf{n}$ and $\mathsf{u}$, respectively, so they are disjoint.

Since $I_0=2t-I_m$, substitution into~\eqref{eq:arrows} yields
\[
 3t\le\omega+I_m+2(s_0+4)+2P+L_s.
\]
Here $m=2q-2-s_0$, and~\eqref{eq:counts} yields $2\omega=2q-4-2s_0-2y-L_E$.
Doubling the last inequality and using~\eqref{eq:visits}, \eqref{eq:Im}, and the bound on $2P$, we obtain
\[
 12y+3s_0+12+3L_s+3L_E
 \le 2q+12-2y+3s_0+3L_s+2L_E-2R_0.
\]
Hence $14y+L_E+2R_0\le2q$.
Each unmatched outer vertex misses at least one edge, so $R_0+L_E\ge s_0$.
This proves the claim.
\end{proof}

By Claim~\ref{cl:product}, \eqref{eq:linearone}, and Claim~\ref{cl:linearzero}, both inequalities of Lemma~\ref{lem:integer} hold.
Thus $y\le y_r$ for the reduced packing.
We must still show that no cycle was deleted.
Since $y\ge y_r-O(1)$ by Claim~\ref{cl:sizes01}, the linear inequalities imply $s_0=O(\sqrt q)$.
In particular, $m=2q+o(q)$ and $y=\gamma_r q+o(q)$.

Reserve one missing incidence at each matched inner vertex, which is possible by parity.
The number of remaining incidences is
\[
 K_0=2\ell-m=(2+4r-10\gamma_r)q+o(q)
 =\begin{cases}4q/7+o(q)&r=0,\\ o(q)&r=1,\end{cases}
\]
by~\eqref{eq:total}.
Every missing $AB$ or $CD$ edge still contributes its outer incidence, and both incidences of a missing edge meeting $E$ remain.
Hence $L_s+2L_E\le K_0$.
For $r=0$ Claim~\ref{cl:linearzero} implies $L_E=o(q)$, and for $r=1$ this follows from the bound on $K_0$.
Since $|A||E|=|D||E|=q(q-1)$, \eqref{eq:counts} yields
\begin{equation}\label{eq:out}
 o_A=(1-\gamma_r)q/2+o(q)\quad \text{and}\quad  o_D=(1-\gamma_r)q/2+o(q).
\end{equation}

If an $AD$ chord was deleted, Lemma~\ref{lem:deleted} and $L_E=o(q)$ yield $q-o(q)$ transversals through its endpoints.
For any visited $c\in C$ with outward chord $ac$, the transversal omits $a$ since its own vertex of $A$ is unmatched.
Let $b$ be its vertex in $B$.
If $ab$ were present, the triangle $abc$ would force $ab$ to have the color of $ac$, which is impossible since the leg at $a$ goes to $E$.
The missing edges so obtained are distinct since the mates $a$ are distinct.
Thus $o_A\le L_{AB}+o(q)$, and by reflection $o_D\le L_{CD}+o(q)$.
This contradicts~\eqref{eq:out}, since $\omega\le L_s+o(q)\le K_0+o(q)$ and $1-\gamma_r$ is $6/7$ or $2/5$.

By reflection it remains to exclude a deleted chord $b_0e_0\in BE$.
Let $\mathcal X$ consist of matched pairs whose endpoints have total missing degree at least three.
Let $\mathcal Y$ consist of the matched pairs $ac$ for which $ab_0$ is missing.
Since $\mu(a)$ is even and $\mu(c)$ is odd, $\mathcal Y\subseteq\mathcal X$.
Each pair in $\mathcal X$ has at least two unreserved incidences, and each pair in $\mathcal Y$ accounts for another at the unmatched vertex $b_0$.
Thus
\begin{equation}\label{eq:unreserved}
 2|\mathcal X|+|\mathcal Y|\le K_0.
\end{equation}
At most $|\mathcal Y|+U_A+L_E=|\mathcal Y|+o(q)$ vertices in $A$ fail to be common neighbors of $b_0,e_0$.
By Lemma~\ref{lem:deleted}, the cycles through these common neighbors that are not transversals use distinct outward $AC$ chords forming a subset $\mathcal Z\subseteq\mathcal Y$.
Hence at most $|\mathcal Y|+|\mathcal Z|+o(q)$ vertices of $D$ are absent from the resulting transversals.

We assign the outward pairs $bd$ whose vertex $d$ occurs on one of these transversals to distinct members of $\mathcal X\setminus\mathcal Z$.
If $bd\in\mathcal X$, choose $bd$ itself.
Otherwise $\mu(d)=0$ and $\mu(b)=1$.
The transversal omits $b$, so it contributes one to $j_1$ at $d$ in~\eqref{eq:mate}.
Since $\mu_C(b)\le1$, we have $T_C(d)+h\le1$.
On the other hand, $2T_C(d)=\Delta_D+1$ by~\eqref{eq:degree}, and $\Delta_D$ is either one or three, allowing for reflection.
It follows that $\Delta_D=1$, $T_C(d)=1$, and $h=0$.
The sizes in Claim~\ref{cl:sizes01} then imply $\Delta_C=2$ in this orientation.
The turn contains $b$ and determines an inward chord $a_ic_i$ by~\eqref{eq:forced}.
By~\eqref{eq:inner}, $\mu(a_i)+\mu(c_i)\ge2-1+2=3$.
Choose this chord, which belongs to $\mathcal X$ and is inward, so it is outside $\mathcal Z$.
Distinct turns yield distinct inward chords, and none is a $BD$ chord.

Adding the number of unvisited vertices of $D$ therefore yields
\[
 o_D\le |\mathcal X|-|\mathcal Z|+|\mathcal Y|+|\mathcal Z|+o(q)
 \le 2K_0/3+o(q).
\]
The last inequality follows from~\eqref{eq:unreserved} and $|\mathcal Y|\le|\mathcal X|$.
For $r=0$ it contradicts $o_D=3q/7+o(q)$ since $3/7>8/21$.
For $r=1$ it contradicts $o_D=q/5+o(q)$.
Thus no cycle was deleted, and $y\le y_r$ holds for the original packing.
$\hfill\qed$

\subsection{The case \texorpdfstring{$r=3$}{r = 3}}\label{sub:upper3}

\noindent\textbf{Proof of the upper bound of Theorem \ref{thm:main} when $r=3$}.
We work first in the reduced packing, where $p\ge q^2+7q/5-o(q)$.

\begin{claim}\label{cl:threeclasses}
Up to reflection, the class sizes in the order $A,B,C,D,E$ are $q+1,q,q+2,q+1,q-1$.
Only $O(1)$ cycles were deleted.
\end{claim}
\begin{proof}
By Lemma~\ref{lem:oddsize}, $s=g+\mathbf1+2\mathbf e_k$ for $k=BC,CD$, or $DE$.
The choice $CD$ yields the required sizes by~\eqref{eq:recover}.
For $k=BC$ we have $(x_A,x_B,x_C,x_D,x_E)=(-1,2,2,-1,1)$.
Both inner differences $\Delta_B,\Delta_C$ equal three, and all matched vertices have even missing degree by~\eqref{eq:parity}.
Summing~\eqref{eq:inner} over the $m$ matched inner vertices yields $2\ell\ge2m$.
This contradicts $m-\ell\ge q-o(q)$ from~\eqref{eq:total}.

For $k=DE$ the five values are $(-1,2,0,1,1)$.
Let $k'=m_D-o_D$ count the $BD$ chords whose leg at $D$ goes to $C$.
Since $\Delta_D=-1$, summing~\eqref{eq:degree} over $D$ yields
\[
 2T_D=L_{DE}-L_{CD}-U_D-2k'.
\]
In $A$ we have $\Delta_A=1$, so twice the number of turns at unmatched vertices is at most $U_A+L_{AE}$.
Among the turns at matched vertices in $A$, at most $k'$ contain the mate, since each requires a distinct inward $BD$ chord by the reflection of~\eqref{eq:forced}.
Every matched vertex of $C$ has even missing degree, and every unmatched one has odd missing degree.
By~\eqref{eq:mate}, twice the number of remaining turns at matched vertices of $A$ is therefore at most $L_{BC}+L_{CD}-U_C$.
Adding the bounds and using $U_A-U_C=|A|-|C|=-1$, we obtain
\[
 2(T_A+T_D)\le L_{AE}+L_{BC}+L_{DE}.
\]
There are $5p-m$ used ordinary edges, of which $2p-m+2(T_A+T_D)$ are in $AB\cup CD$ by~\eqref{eq:counts}.
It follows that
\[
\begin{aligned}
 |A||E|+|B||C|+|D||E|=3p-2(T_A+T_D)+L_{AE}+L_{BC}+L_{DE}\ge3p.
\end{aligned}
\]
The left side equals $3q^2+4q$, whereas $3p\ge3q^2+21q/5-o(q)$, a contradiction.

With the stated sizes, $|A||E|=q^2-1$.
Every cycle of the original packing avoiding all chords uses an $AE$ edge.
Thus the original packing has at least $y_3+1$ chords, which exceeds $(1+\varepsilon)q$ for some fixed $\varepsilon>0$.
Lemma~\ref{lem:matching} bounds the number of deletions by $O(1)$.
\end{proof}

In these classes, $\Delta_A=\Delta_B=1$ and $\Delta_D=3$.
By~\eqref{eq:parity}, every matched vertex outside $E$ has even missing degree and every unmatched vertex outside $E$ has odd missing degree.
Let $d_0=U_A$, $k=m_D$, and $\sigma=\ell-k+1$.
There are $q-k$ unmatched vertices in $B$ and $q-k+1$ in $D$.
Since $m=q+1-d_0+k$ and $\rho=0$, \eqref{eq:total} becomes
\begin{equation}\label{eq:three}
 5y=7q+2-d_0-\sigma.
\end{equation}
Thus we need to prove $d_0+\sigma\ge1$ and to exclude any deleted cycles.

Let $\mathcal J$ index the complete pairs $b_jd_j$.
For $v\in D$ let $h(v)$ count the turns at $v$ whose cycles omit its mate, counting all turns there if $v$ is unmatched.
Let $H=\sum_{v\in D}h(v)$ and $\tau=L_{AE}+H-|\mathcal J|$.

\begin{claim}\label{cl:threebudget}
We have $0\le\tau\le\sigma$ and $L_{CD}\le2\sigma$.
Every unmatched vertex in $A\cup B\cup D$ has missing degree at most $1+2\sigma$.
\end{claim}

\begin{proof}
For each $j\in\mathcal J$, we select a missing $AE$ edge or a turn counted by $H$.
By Lemma~\ref{lem:complete}, there is a cycle $P_i=a_i b_j c' d_j c_i$, and $S_j$ contains a path $c_i b_j d_j c''$ with $c''\in C$.
Since $S_j$ has no further chord, its last vertex lies in $B$ or $D$.

If this vertex is $b'\in B$, the edge $a_ib'$ is missing.
Indeed, the triangle on $a_ic_i$ through $b'$ would force $a_ib'$ to have color $P_i$ or $S_j$.
The cycle $P_i$ already uses two edges at $a_i$, and $S_j$ uses two at $b'$.
Since the leg at $a_i$ goes to $B$ and $\Delta_A=1$, \eqref{eq:degree} yields $\mu_E(a_i)\ge\mu_B(a_i)\ge1$.
Select one missing edge from $a_i$ to $E$.
If the last vertex is $v\in D$, select the turn at $v$ in $S_j$.
The only vertex of $B$ in $S_j$ is $b_j$, mated to $d_j\ne v$, so this turn contributes to $H$.
Distinct $j$ yield distinct $P_i$ and distinct $S_j$.
Thus the selected edges are distinct, as are the selected turns, so $|\mathcal J|\le L_{AE}+H$ and $\tau\ge0$.

Every missing edge outside $AE$ has exactly one endpoint in $B\cup D$.
At a matched $v\in D$ with mate $b$, \eqref{eq:mate} yields $2h(v)\le\mu(b)$.
At an unmatched $v\in D$, \eqref{eq:degree} yields $2h(v)=3+\mu(v)-2\mu_C(v)$.
Now $\sigma-\tau=(\ell-L_{AE})-H-(k-|\mathcal J|)+1$.
Each complete pair contributes zero to the first two terms, by Lemma~\ref{lem:complete}.
Subtract one for each incomplete pair and distribute the final $1$ as $+1$ per unmatched vertex of $D$ and $-1$ per unmatched vertex of $B$.
This yields
\begin{equation}\label{eq:threesum}
\begin{aligned}
 \sigma-\tau
 &=\sum_{\substack{bv\in\mathcal M\cap BD\\\mu(b)+\mu(v)>0}}
  \bigl(\mu(b)+\mu(v)-h(v)-1\bigr)\\
 &\quad+\sum_{\substack{b\in B\\b\ \mathrm{unmatched}}}(\mu(b)-1)
 +\sum_{\substack{v\in D\\v\ \mathrm{unmatched}}}
 \left(\frac{\mu(v)-1}{2}+\mu_C(v)\right).
\end{aligned}
\end{equation}
Since $2h(v)\le\mu(b)$, each term of the first sum is at least $(\mu(b)+\mu(v)-2)/2+\mu(v)/2$.
This is nonnegative since an incomplete pair has positive even total missing degree.
The other terms are nonnegative by parity.
Thus $\sigma\ge\tau\ge0$.
Each missing $CD$ edge contributes at least $1/2$ through its endpoint in $D$, so $L_{CD}\le2\sigma$.
The last two sums bound the missing degree of every unmatched vertex of $B$ or $D$ by $1+2\sigma$.
If $a\in A$ is unmatched, none of its missing $AE$ edges was selected.
Therefore $\mu_E(a)\le\tau$ and~\eqref{eq:degree} implies $\mu_B(a)\le1+\mu_E(a)$.
This proves the remaining bound.
\end{proof}

\begin{claim}\label{cl:strictthree}
We have $d_0+\sigma\ge1$.
\end{claim}
\begin{proof}
Otherwise $d_0=\sigma=0$, since both are nonnegative integers.
Then $L_{CD}=\tau=0$ by Claim~\ref{cl:threebudget}, so every turn counted by $H$ was selected in the preceding proof.
In particular, each such turn lies in a cycle $S_j$ with $j\in\mathcal J$.

All vertices of $A$ are matched, leaving exactly one unmatched vertex $c_*\in C$.
It is adjacent to all $q+1$ vertices of $D$ and at most $q$ vertices of $B$.
As it has no chord, it has strictly more turns toward $D$ than toward $B$.
We will map its turns toward $D$ injectively to its turns toward $B$.

A turn at $c_*$ toward $D$ occurs in a reflected cycle of type $\mathrm{I}$.
The outer turn of this cycle is counted by $H$, since the only vertex in $B$ is matched to the other vertex in $D$.
It follows from the selection above that the two relevant cycles are
\[
 S_j=b_j c_i v c_* d_j\quad \text{and}\quad  P_i=a_i b_j c' d_j c_i
 \quad\text{for some }j\in\mathcal J.
\]
By completeness, the used degrees at $d_j$ and $b_j$ are $(q+2)+(q-1)+1=2q+2$ and $(q+1)+(q+2)+1=2q+4$, respectively.
Thus $d_j$ lies on $q+1$ cycles and $b_j$ lies on $q+2$.
By Lemma~\ref{lem:complete}, the $q-1$ cycles at $d_j$ other than $P_i,S_j$ are transversals through $b_j$.
This leaves just one further cycle at $b_j$.
At $d_j$ these transversals use all vertices of $C$ except $c',c_i,c_*$.
They use the same $C$ vertices at $b_j$, where $c'$ and $c_i$ already occur in $P_i$ and $S_j$.
Hence the further cycle uses $b_jc_*$.
Since $b_j$ has no turn, it contains a path $a_h b_j c_*$ with $h\ne i$, as $a_ib_j$ already belongs to $P_i$.

Completeness ensures that $b_jc_h$ is present.
It lies in $P_i$ or a common transversal, since $c_h\ne c_i,c_*$.
Thus its color differs both from $P_h$ and from that of the further cycle.
The triangle $a_h b_j c_h$ forces the further cycle to be $P_h$.
The path $c_h a_h b_j c_*$ closes through $B$ or $D$ because $c_*$ is unmatched.
A closing vertex in $D$ would differ from $d_j$ since $c_*d_j$ belongs to $S_j$.
It would yield a turn counted by $H$ in the $AC$ cycle $P_h$, although all these turns were selected in $BD$ cycles.
Thus the closing vertex is in $B$.

The resulting turn at $c_*$ is toward $B$.
Of its two neighbors only $b_j$ belongs to a complete pair, since the closing vertex turns toward $C$ and Lemma~\ref{lem:complete} forbids such a turn at a complete pair.
We can therefore recover $j$ and the original turn in $S_j$.
This proves injectivity and contradicts the strict inequality between the two numbers of turns.
\end{proof}

By~\eqref{eq:three} and Claim~\ref{cl:strictthree}, the reduced packing satisfies $5y\le7q+1$.
Since Section~\ref{sec:lower} and Claim~\ref{cl:threeclasses} yield $y\ge y_3-O(1)$, we have $d_0,\sigma=O(1)$.
Consequently $L_{CD}=O(1)$, and all unmatched vertices of $A,B,D$ have bounded missing degree.
By~\eqref{eq:counts},
\[
 2T_D=(q+2)(q+1)-L_{CD}-p+q+1-d_0=13q/5+O(1).
\]

Let $\mathcal I$ index the cycles $P_i$ of form~\eqref{eq:forced} for which $\mu_E(a_i)=0$.
Each turn at a matched vertex of $D$ containing its mate determines either an index in $\mathcal I$ or a missing $AE$ edge at the corresponding $a_i$.
Distinct turns of this kind determine distinct $i$.
All other turns in $D$ contribute to $H$.
Thus
\begin{equation}\label{eq:many}
 T_D\le|\mathcal I|+L_{AE}+H=|\mathcal I|+|\mathcal J|+\tau,
 \qquad |\mathcal I|+|\mathcal J|\ge13q/10-O(1).
\end{equation}

For $j\in\mathcal J$ every transversal through $d_j$ contains $b_j$ by Lemma~\ref{lem:complete}.
For $i\in\mathcal I$ and $j\in\mathcal J$, a transversal $abcde$ with $b=b_j$ satisfies
\begin{equation}\label{eq:iff}
 a=a_i\quad\Longleftrightarrow\quad c=c_i.
\end{equation}
Indeed, $\Delta_A=1$ and the leg at $a_i$ goes to $B$, so~\eqref{eq:degree} implies $\mu_B(a_i)\le\mu_E(a_i)=0$.
Both $a_ib_j$ and $b_jc_i$ are present.
If the only $B$ vertex of $P_i$ differs from $b_j$, the triangle $a_ib_jc_i$ forces these two edges to have the same color.
Otherwise $a_ib_j$ belongs to $P_i$ and $b_jc_i$ to $S_j$, so neither belongs to a transversal.
This proves~\eqref{eq:iff}.

We now exclude each possible deleted chord by Lemma~\ref{lem:deleted}.
If an $AD$ chord was deleted, its endpoints have bounded missing degree, so there are $q-O(1)$ transversals through them with distinct vertices in each of $B,C$.
At most $|B|-|\mathcal J|+|C|-|\mathcal I|\le7q/10+O(1)$ of these transversals avoid one of the two indexed sets by~\eqref{eq:many}.
Thus one contains both $b_j$ and $c_i$ with $j\in\mathcal J$ and $i\in\mathcal I$.
By~\eqref{eq:iff} its unmatched endpoint in $A$ equals $a_i$, a contradiction.

If $c_0e_0\in CE$ was deleted, then every $d_j$ with $j\in\mathcal J$ is a common neighbor by completeness.
At most $\mu_D(c_0)\le L_{CD}=O(1)$ of the corresponding cycles fail to be transversals.
The transversals have distinct vertices in $A$, and $|\mathcal I|+|\mathcal J|-|A|\ge3q/10-O(1)$.
Thus one contains $a_i$ with $i\in\mathcal I$.
It also contains the mate $b_j$ of its vertex $d_j$, so~\eqref{eq:iff} forces $c_0=c_i$, again impossible.

\Needspace{5\baselineskip}
Finally, if $b_0e_0\in BE$ was deleted, then all $a_i$ with $i\in\mathcal I$ are adjacent to $e_0$ and all but $O(1)$ are adjacent to $b_0$.
Since $\mu_A(b_0)=O(1)$, at least $|\mathcal I|-O(1)$ transversals result.
Their distinct vertices in $D$ include some $d_j$ with $j\in\mathcal J$ by~\eqref{eq:many}.
This forces $b_0=b_j$, contrary to $b_0$ being unmatched. So
there were no deletions, and the original packing satisfies $y\le\lfloor(7q+1)/5\rfloor$.
$\hfill\qed$

\medskip
\noindent\textbf{Proof of Theorem \ref{thm:main}}.
For each $r\in\{0,1,2,3,4\}$, the construction in Section~\ref{sec:lower} has $q^2+y_r$ cycles.
The preceding upper bounds show that an extremal packing has at most $q^2+y_r$ cycles in every case.
Hence $\ex_{C_5}(C_3,5q+r)=q^2+y_r$ for all sufficiently large $q$.
$\hfill\qed$

\section*{Acknowledgements}
This research is supported by the National Key R\&D Program of China under grant number 2024YFA1013900, the NSFC under grant number 12471327, and the China Postdoctoral Science Foundation under grant number 2026M793375.

\section*{Declaration}
\noindent\textbf{Conflict of interest.}
The authors declare that they have no known competing financial interests or personal relationships that could have appeared to influence the work reported in this paper.

\noindent\textbf{Data availability.}
No data were used for the research described in this article.

\noindent\textbf{AI Declaration}
The authors used ChatGPT (GPT-6.2) to assist in discussing proof strategies, checking proofs, and improving exposition.

\end{document}